\documentclass[11pt,a4paper]{article}
\usepackage[margin=26.5mm,top=25mm,bottom=26mm]{geometry}
\usepackage[T1]{fontenc}
\usepackage{lmodern,amsmath,amssymb,amsfonts,amsthm,microtype,booktabs}
\usepackage[unicode,hidelinks]{hyperref}
\hypersetup{pdftitle={Ordinal ranks of Skolem functions and Gurevič's exponential-constant problem},pdfauthor={Andreas Weiermann},
  pdfsubject={Individual ranks of Skolem functions and equality of exponential constants},
  pdfkeywords={Skolem functions, ordinal ranks, eventual dominance, exponential constants}}
\newtheorem{theorem}{Theorem}[section]
\newtheorem{proposition}[theorem]{Proposition}
\newtheorem{corollary}[theorem]{Corollary}
\newtheorem{lemma}[theorem]{Lemma}
\theoremstyle{definition}
\newtheorem{example}{Example}[subsection]
\newcommand{\SC}{\mathrm{SC}_{\mathbb R}}
\newcommand{\lead}{\operatorname{LE}}
\DeclareMathOperator{\ot}{otp}
\title{Ordinal ranks of Skolem functions and\\
       Gurevi\v{c}'s exponential-constant problem}
\author{Andreas Weiermann\\[2pt]{\small Department of Mathematics, Ghent University}}
\date{23 December 2026}
\begin{document}
\maketitle
\begin{abstract}
Skolem's exponential functions form a well-order under eventual
dominance. We study how their ordinal ranks record equalities
between positive exponential constants. For two expressions built
from $1$ by addition, multiplication, division and the real exponential,
let $h$ be the greatest number of nested exponentials in either one.
We construct Skolem functions $f,g<2^{2^x}$ for which the first $2h+3$ coefficient
positions in the leading Cantor exponents of $\rho(f)$ and $\rho(g)$
suffice to decide equality. The bound on $f,g$ is independent of $h$.

At $W=x^{x^2+x}$ we project polynomially bounded ratios $f/W$
onto their asymptotic Laurent expansions in $1/x$. Every fibre
has order type $\omega^{\omega^4+\omega^2\cdot2}$. For integers $n\ge1$,
one plus a coefficient of $\rho(nW)$ counts polynomials with nonnegative
integer coefficients whose value at the sequence $(\exp(e^j))_{j\ge0}$
is at most $n$. One plus a coefficient of $\rho(nxW)$ counts their
distinct values. Both counts include zero. These results use no
Schanuel hypothesis.

Under the real Schanuel inequality we give a direct proof of
Gurevi\v{c}'s specialization assertion and an equality algorithm.
We explain how specialization also follows from Macintyre's
universal exponential field.

Section~8 and Appendix~A announce results from three unpublished
manuscripts extending the bounds of arXiv:2609.12740. For the iterates
$E_n$ of $u\mapsto2^u$ and $\omega_n$ of $\alpha\mapsto\omega^\alpha$,
these include $\rho(E_n(x^d))=\omega_{n+1}(2d)$ for $n,d\ge2$ and
$\rho(E_n(x^x))=\omega_{n+2}(3)$ for $n\ge1$.
Taking the rank companion's assignment through $2^{(x+1)2^x}$ and
its structural lemmas as inputs, Appendix~B extends the assignment
through $F=2^{(x+1)2^x+x}+2^{x2^x}x^x$. On $0<f\le F$, computing
ranks and recovering canonical terms from ranks are each Turing
equivalent to equality of positive exponential constants.
The extension requires no Schanuel hypothesis.
\end{abstract}

\begingroup\small
\par
\endgroup

\section{Introduction}

Skolem's exponential functions \cite{Skolem56} are generated from
the constant $1$ and the identity function $x$ by pointwise addition,
multiplication and exponentiation. We call their restrictions to the
positive integers \emph{Skolem functions} and denote this class by
$\mathrm{Sk}$. We identify terms that define the same function.

Write $f<g$ if $f(n)<g(n)$ for all sufficiently large $n$.
Hardy's comparison theorem for logarithmico-exponential functions
\cite{Hardy} gives totality of this order. The terms define germs on
the positive real line with the same eventual order \cite{BM,Dahn}.
Richardson \cite{Richardson} gives an algorithm for identity.
Ehrenfeucht \cite{Ehrenfeucht} proved well-ordering.
The rank of $f$ is
\[
             \rho(f)=\ot\{g\in\mathrm{Sk}:g<f\}.
\]
In particular $\rho(1)=0$. We write $\mathbb N_0=\{0,1,2,\ldots\}$.
In auxiliary sums and coefficient sets the empty sum is zero.
Whenever zero is adjoined to a Skolem cut it is a new least element.
The rank $\rho$ always refers to the positive Skolem functions.

\paragraph{The state of the problem after arXiv:2609.12740.}
Skolem \cite{Skolem56} obtained the lower bound $\varepsilon_0$
already for the subclass generated from $1,x$ by addition,
multiplication and $g\mapsto x^g$. Levitz \cite{Levitz} bounded the
full order type by the first fixed point of the enumeration of the
epsilon numbers. The author's preprint
\cite[Theorem~24.1 and Corollary~26.2]{AWbounds}, dated 9 September
2026 and posted on 11 September, gives bounds below finite
exponential towers. By cofinality these yield the upper bound
$\ot(\mathrm{Sk})\le\varepsilon_0$ and hence equality. We treat
this upper bound and the finite-tower estimates as external results
from that preprint. We ask how to locate individual functions in
the order. The calculations in Sections~\ref{sec:unconditional-constants}--\ref{sec:counts}
do not require the order type of the full class.

Let $E_n$ and $\omega_n$ be the $n$-fold iterates of $u\mapsto 2^u$
and $\alpha\mapsto\omega^\alpha$, respectively. Consider the rank of
$E_3(x^2)$. The general bound in \cite[Theorem~24.1]{AWbounds}
gives $\omega_{11}(1)$ at height three. The sharper estimate specific
to this height \cite[Proposition~25.1, p.~37]{AWbounds} and the exact
rank announced in \cite[Theorem~21]{AWpartI} give, respectively,
\[
               \rho(E_3(x^2))<\omega_{10}(1)
       \qquad\text{and}\qquad
               \rho(E_3(x^2))=\omega_4(4).
\]
Even the exact value gives only an upper bound on the rank of an
arbitrary input $f<E_3(x^2)$. To find $\rho(f)$ one must compute the
order type of the predecessors of $f$. An algorithm comparing
individual pairs need not supply that order type.

\paragraph{Gurevi\v{c}'s question.}
Write $E^+$ for the real constants represented by closed expressions
in $1,+,\cdot,/$ and the real exponential. We denote by $Z_+$ the decision problem
of whether two given closed expressions have the same value at base $e$. Richardson's realization of exponential
constants by limits of ratios of Skolem functions and Gurevi\v{c}'s
comparison theorem give the classical equivalence between $E^+$ equality
and eventual comparison below $2^{2^x}$ \cite{AJ,Gurevic,Richardson}.
Gurevi\v{c} records the following
sufficient hypothesis for its decidability \cite[p.~560]{Gurevic}.
For $b>0$, let $t_b$ be obtained recursively from $t$ by interpreting
each exponential as $u\mapsto b^u$. The assertion is
\begin{equation}\label{eq:specialization}
       s_e=t_e \quad\Longrightarrow\quad s_b=t_b
                       \quad\text{for all }b>0 .
\end{equation}
The converse follows by taking $b=e$. As Gurevi\v{c} explains,
\eqref{eq:specialization} reduces $Z_+$ to an identity problem
covered by Richardson's algorithm \cite{Richardson}.

\paragraph{The real Schanuel inequality.}
For Stephen Schanuel's conjecture see Lang \cite[pp.~30--31]{Lang}.
OpenAI presents a proof in \cite[Theorem~1.1]{OAI}.
Andrew Sutherland reports
\href{https://math.mit.edu/~drew/schanuel/}{independent checks of the
Lean formalization} (19 December 2026). His report distinguishes
checking formal statements from assessing the exposition in the preprint.
We make the real case \eqref{sch:real-input} explicit throughout.
Macintyre and Wilkie \cite{MW} derive decidability of the real
exponential field from this inequality.

One of our original aims was to derive new results in number theory
from the ordinal assignment $f\mapsto\rho(f)$.
Theorem~\ref{th:counts} illustrates the idea. If the two rank coefficients in
\eqref{eq:two-sequences} agree for arbitrarily large integers $n$,
then the numbers $\exp(e^j)$, $j\ge0$, are algebraically independent
over $\mathbb Q$. The proof of Schanuel's conjecture presented in \cite{OAI}
makes this particular route unnecessary. Its real case gives the
independence directly (Corollary~\ref{cor:generators}).

\paragraph{What the reductions measure.}
Without invoking \eqref{sch:real-input}, we determine the order type
of each fibre at $W$ and identify exactly what two coefficients count.
The comparison in Section~\ref{sec:leading} and the translations
in Section~\ref{sec:rankannouncement} give elementary reductions
from equality to rank data. In the reverse direction one must
compute the order type below an arbitrary input. For the extension
in Appendix~\ref{app:extension} this requires the earlier assignment
and the structural results listed there.

With \eqref{sch:real-input}, $Z_+$ is decidable, so all problems of
that degree are computable. In Sections~\ref{gw:local}--\ref{sec:counts}
the relation ideal $I$ is zero, the set $\mathcal N$ in
Theorem~\ref{gw:singleclass} is empty, the two counts coincide and every
transcendence defect $d_m$ is zero. The fibre calculation still
gives the actual ranks, and Theorem~\ref{thm:leading} still bounds
the number of coefficient positions our construction reads.
We claim neither a nonzero Turing degree nor optimality of that width.

\paragraph{How many coefficients suffice?}

The exponential depth of an expression is the maximum number of
exponentials on a branch of its syntax tree. For two inputs of depth
at most $h$, Theorem~\ref{thm:leading} reduces equality to comparing
the first $2h+3$ coefficient positions in the leading Cantor exponents
of two ranks. This reduction is independent of \eqref{sch:real-input}.

Why do Skolem functions below $2^{2^x}$ suffice at every depth?
Start with $u_x=(1+1/x)^x\to e$. A second application of the same
approximation gives
\[
  \left(1+\frac{u_x}{x}\right)^x
  =\frac{\bigl(x^{x+1}+(x+1)^x\bigr)^x}{x^{x^2+x}}
  =\frac{T}{W}\longrightarrow e^e .
\]
The displayed numerator $T$ and denominator $W$ are Skolem functions
whose logarithms are $O(x^2\log x)$. In general, Richardson's
construction replaces $A/B\to t$ by $(xB+A)^x/(xB)^x\to e^t$.
Each such step raises the power of $x$ in the logarithmic bound by
one, giving $O(x^h\log x)$ at depth $h$. Even the two functions
used for the rank comparison have logarithms
$O(x^{h+2}\log x)=o(2^x)$ for every fixed $h$
(take $M=2$ in the proof of Theorem~\ref{thm:leading}).
Thus both lie below $2^{2^x}$.

The same example gives a comparison in the smaller interval
$[W,xW)$. Replacing $u_x$ by $2u_x$ gives
$T'=(x^{x+1}+2(x+1)^x)^x$ with $T'/W\to(e^e)^2$.
For any positive integers $p,q$, Corollary~\ref{gw:heightone} gives
\begin{equation}\label{eq:introexample}
 e^e=p/q\quad\Longleftrightarrow\quad
       \rho(q^2 T'+p^2 W)<\rho(2pqT).
\end{equation}
Both arguments of $\rho$ are eventually between $W$ and $xW$.
When the two proposed constants agree, the constant term of the
normalized difference vanishes and its coefficient of $1/x$ is strictly
negative. This sign distinguishes equality from arbitrarily close
inequality. Formula~\eqref{eq:introexample} tests each proposed rational
value by a rank comparison. Under \eqref{sch:real-input}, Corollary~\ref{cor:generators}
gives algebraic independence of $e$ and $e^e$, so the strict
inequality never holds for positive integers $p,q$. The proof of
the equivalence itself uses only the first-order error term.

\paragraph{Results proved here and results announced.}
Section~\ref{sec:rankbound} gives a rank bound from the single
integer $f(2)$ using the preprint bound. Sections~\ref{sec:unconditional-constants}--\ref{sec:counts}
give the conditional specialization theorem and the comparison
and counting results. In particular Theorem~\ref{th:fixed-fibre} determines the
order type of every fibre of the projection at $W$.
The identities \eqref{eq:two-sequences} express the two counts of
Section~\ref{sec:counts} as one plus the respective coefficients of
$\rho(nW)$ and $\rho(nxW)$, since both counts include zero.
The identities hold unconditionally. We use \eqref{sch:real-input}
to show that the counts agree. Theorem~\ref{th:counts}(ii) relates the
growth of the two counts to transcendence degree.

The proof of linear independence in Section~\ref{gw:local} is
specific to the functions used here. Mayeux and Szumowicz prove
the general independence theorem in their December preprint
\cite[Corollary~1.3]{MS}. Together with their Theorem~1.1 this
settles the two conjectures on additive atoms in
\cite[pp.~8--9]{Gurevic93}. Independence of the functions is
distinct from independence of their limiting ratios.

Section~\ref{sec:rankannouncement} and Appendix~\ref{app:exact-ranks}
report subsequent work on ranks as of 23 December 2026.
Appendix~\ref{app:extension} proves the extension in
Theorem~\ref{th:exact-oracle} through
$F=2^{(x+1)2^x+x}+2^{x2^x}x^x$, starting from the earlier
results of \cite{companion} listed at the beginning of that appendix.
The proof determines where
half-integer coefficients can occur and how to count distinct
functions when their first coefficients agree. It also proves a
sharp bound for the number of mixed moments needed to separate them.
For the remaining announcements we refer to
\cite{AWpartI,AWlong,companion}. The proofs in
Sections~\ref{sec:rankbound}--\ref{sec:counts} are independent
of these announcements.

\section{A rank bound from a single value}
\label{sec:rankbound}

Set $E_0(u)=u$, $E_{n+1}(u)=2^{E_n(u)}$, and set $\omega_0(a)=a$,
$\omega_{j+1}(a)=\omega^{\omega_j(a)}$. The estimate we use from
\cite[Theorem~24.1, pp.~36--37]{AWbounds} is
\[
  \rho(E_n(x^d))<\omega_{2+n(n+3)/2}(1)
                      \qquad(n\ge1,\ d\ge2).
\]
The \emph{grade} of a term $f$ is $f(2)$. We use it twice.
Here it bounds the tower height needed to dominate $f$.
In Section~\ref{sec:rankannouncement} and Appendix~\ref{app:extension}
it bounds the search for presentations, even without any tower estimate.

\begin{proposition}\label{pr:at-two}
Let $f$ be a Skolem function with $N=f(2)\ge3$. Then
\[
   f<E_{N-2}(x),\qquad
   \rho(f)<\omega_{\,2+(N-2)(N+1)/2}(1).
\]
\end{proposition}
\begin{proof}
Fold all constant subterms to numerals and simplify powers and products
involving the unit. Assign height $q=0$ to numerals and to $x$.
Above two children of heights $a,b$, assign $1+\max(a,b)$ to a sum or
product and $2+\max(a,b)$ to a power. The function represented by a term of height $q$ is eventually
at most $E_q(x)$, strictly so at every surviving operation. Indeed, if
both children are bounded by $A=E_{\max(a,b)}(x)$, then $2A,A^2<2^A$
and $A^A<2^{2^A}$ for large $x$.

Every subterm with value $m$ at $2$ has height at most $\max(0,m-2)$.
This holds for leaves. After constant folding and the unit simplifications,
a subterm with value one at $2$ is the numeral $1$: a sum has value at
least two, and a surviving product or power has two nonunit operands.
A surviving sum therefore has a summand of value at least two and its
value exceeds the larger summand by at least one.
For a product or power, both values $b,c$ are at least two and
$bc\ge\max(b,c)+1$, $b^c\ge\max(b,c)+2$. These inequalities give
the assertion by induction. Hence $f<E_{N-2}(x)$, also for a constant
$f=N$. Apply the finite-tower estimate above with $n=N-2$ and $d=2$
to bound $\rho(E_{N-2}(x^2))$.
\end{proof}
The same simplification gives a finite search at any fixed grade.
In the binary syntax with leaves $1,x$, a reduced term of grade $N$
has at most $N$ leaves. Indeed addition adds the grades, while
$bc,b^c\ge b+c$ for integers $b,c\ge2$. Expand any folded numeral
into a sum of units. There are finitely many labelled trees with the
resulting leaf bound. The finiteness argument uses only positivity.

For the two small values omitted from the proposition, the reduced
terms with $f(2)\le2$ represent just $1,2,x$. Their ranks are
$0,1,\omega$, respectively.

\section{Specialization and equality of exponential constants}
\label{sec:unconditional-constants}

For $\mathbb Q$-linearly independent reals $v_1,\ldots,v_r$,
our hypothesis is the following real case of the statement
in \cite[Theorem~1.1]{OAI}.
\begin{equation*}
 \operatorname{trdeg}_{\mathbb Q}
 \mathbb Q(v_1,\ldots,v_r,\exp(v_1),\ldots,\exp(v_r))\ge r.
 \tag{$\SC$}\label{sch:real-input}
\end{equation*}

\paragraph{Relation to Macintyre's theorem.}
The specialization assertion already follows from Macintyre
\cite[\S\S3.2--3.3, Theorem~4]{Macintyre}. The field version matters
because our expressions admit division. Under \eqref{sch:real-input}
the exponential subfield of $(\mathbb R,\exp)$ generated by $1$ is
universal on the empty set of generators. For each $b>0$ it therefore
admits a specialization to the exponential subfield generated by $1$
in $(\mathbb R,u\mapsto b^u)$. The domain is an exponential subring
containing $\mathbb Q$. It contains the inverse of each element
in the domain whose image is nonzero. Induction on a positive
expression $t$ now puts $t_e$ in the domain with image $t_b>0$.
In particular the image of every denominator is positive, even for
$b=1$. Equal values thus have equal images.

Macintyre also discusses the decision problem \cite[\S4]{Macintyre}.
We give the finite calculation for this language, keeping track of
the identities valid under every change of base. This separates the
unconditional certificates from the uses of \eqref{sch:real-input}.

\begin{theorem}[Conditional specialization]\label{th:specialize}
Assume \eqref{sch:real-input}. For closed expressions $s,t$ in $1,+,\cdot,/$ and $\exp$, equality
$s_e=t_e$ implies $s_b=t_b$ for every real $b>0$. Equality is
decidable uniformly in the two expressions.
\end{theorem}
\begin{proof}
List the arguments of all exponential occurrences in both expressions,
placing each inner occurrence before its enclosing occurrence.
Process the list in that order. Keep arguments $v_1,\ldots,v_r$
whose values at $e$ form a rational basis of the arguments processed
so far. The invariant is that each recorded rational linear
representation of an argument holds at every $b>0$, interpreting all
exponentials with base $b$.

At any stage put $z_i=\exp((v_i)_e)$. Each $(v_i)_e$ belongs to an
algebraic extension of $\mathbb Q(z_1,\ldots,z_{i-1})$: its inner
exponentials are products of rational powers of the earlier $z_j$.
Consequently Schanuel's inequality gives transcendence degree at
least $r$ for $\mathbb Q(z_1,\ldots,z_r)$ itself. The $z_i$ are
therefore algebraically independent. The same holds for their
positive $m$th roots for any common denominator $m\ge1$.

For the next argument $u$, choose $m$ clearing the coefficients
needed for the inner exponential occurrences in $u$ and the retained
arguments. By the invariant these expressions are rational functions
over $\mathbb Q$ of the variables
\[
             X_i(b)=b^{(v_i)_b/m}.
\]
Negative powers are allowed here, since the variables are positive.
Use the denominators supplied by the expressions, which never vanish
for positive $b$. At $b=e$ a rational linear relation between $u$
and the $v_i$ is equivalent, after clearing denominators, to a formal
polynomial identity by the independence just proved. Comparing
coefficients and solving a finite rational linear system thus decides
whether $u$ is in the span. In the affirmative case the same identity
holds on substitution of $X_i(b)$ for every $b>0$. Otherwise append
$u$ to the basis. This proves the invariant, starting with the empty
basis and rational constants.

Finally express $s,t$ themselves in the same way, enlarging $m$ once
more if necessary. Polynomial identity decides equality at $e$ and
implies equality at every positive base. The converse follows by
specialization at $e$.
\end{proof}

\paragraph{Correctness and termination.}
The formal calculation always terminates. Even without
\eqref{sch:real-input}, each accepted rational relation is a formal
identity valid at every positive base, by induction on the list.
Thus a positive answer certifies equality unconditionally.
A negative answer requires the independence argument above.
Without it, the calculation might miss a relation among the actual
values at $e$.

There is also a version that gives only certified answers. Accept
formal identities as before. In every other case refine rational
intervals for $s_e,t_e$ until they are disjoint, and only then
report inequality. This procedure is correct whenever it stops.
Under \eqref{sch:real-input} it always stops. Richardson's
zero test for the larger class of elementary numbers
\cite{Richardson97} likewise has unconditional correctness on
termination, with termination guaranteed by the complex Schanuel
inequality.

\begin{corollary}\label{cor:generators}
Assume \eqref{sch:real-input}. For each $d\ge0$ the numbers $Y_j=\exp(e^j)$, $0\le j\le d$,
are algebraically independent over $\mathbb Q$. In particular
$e^e$ is transcendental over $\mathbb Q(e)$.
\end{corollary}
\begin{proof}
The numbers $1,e,\ldots,e^d$ are rationally linearly independent
by transcendence of $e$. Apply Schanuel's inequality to this tuple.
Its entries already belong to the field generated by the exponentials,
since $Y_0=e$. That field has $d+1$ generators and transcendence
degree at least $d+1$.
\end{proof}

\paragraph{The first two depths.}
At exponential depth at most one, equality and order in $E^+$ are uniformly
decidable. The arguments of all exponentials are positive rationals. Choose a
common denominator $m$ for these arguments and put $t=e^{1/m}$. Each input is
then a rational function of $t$. Since $t^m=e$ is transcendental,
cross-multiplication decides equality by a polynomial identity over
$\mathbb Q$. For unequal inputs, rational interval approximations eventually
give the sign of their difference. We shall use the effectively presented field
\[
                  K_{\exp}=\bigcup_{m\ge1}\mathbb Q(e^{1/m}).
\]
It is algebraic over $\mathbb Q(e)$ and has transcendence degree one.

At depth two, clearing denominators and multiplying exponentials reduces
equality to the vanishing of a sum $\sum_i c_i\exp(u_i)$ with $c_i,u_i\in K_{\exp}$.
Group the indices for which $u_i-u_j\in\mathbb Q$. Rational-function
arithmetic decides this condition and recovers the rational value. Each factor
$\exp(u_i-u_j)$ can then be absorbed into the coefficient, enlarging $m$ if
necessary. When a single group remains, its coefficient decides equality.
More generally, if all coefficients vanish the inputs agree, and if all
surviving coefficients have the same sign that sign decides the comparison.
Under \eqref{sch:real-input} distinct groups cannot cancel. Choose a rational basis
$1,w_1,\ldots,w_r$ of the span of $1$ and the $u_i$.
Since $K_{\exp}$ is algebraic over $\mathbb Q(e)$, Schanuel's
inequality for this basis makes the $\exp(w_i)$ algebraically
independent over $K_{\exp}$. After extracting common roots, the
different groups give distinct Laurent monomials in independent
variables. Thus equality holds exactly when every group coefficient
vanishes.

\paragraph{Exceptional indices.}
For $u\in E^+$ put $Y_n(u)=\exp(ue^n)$ for $n\ge0$, so $Y_n(1)=Y_n$.
Call $n$ \emph{exceptional for $u$} if $Y_n(u)$ is algebraic over
$K_{\exp}$. At any other index, evaluation at $Y_n(u)$ preserves
all nonzero polynomials in one variable over $K_{\exp}$.

\begin{corollary}\label{cor:exceptional}
Assume \eqref{sch:real-input}. An index $n$ is exceptional for $u$
if and only if $ue^n\in\mathbb Q$. This condition is decidable for
given $u,n$, and at most one index is exceptional.
\end{corollary}
\begin{proof}
Start the construction of Theorem~\ref{th:specialize} with $1$,
process all inner arguments and finally process $ue^n$ itself.
If it is outside the current span, append it to the basis. In that
case its new coordinate is $1$ and all earlier coordinates are zero.
In either case write $ue^n=q_0+\sum_{i=1}^r q_i v_i$ in the
\emph{final} basis $1,v_1,\ldots,v_r$. The $\exp(v_i)$ are
algebraically independent over $K_{\exp}$ by the theorem's proof,
since $K_{\exp}$ is algebraic over $\mathbb Q(e)$. If $q_i=0$
for all $i\ge1$, then $Y_n(u)\in K_{\exp}$. Otherwise, for a
common denominator $m$, the identity
\[
 Y_n(u)^m=e^{mq_0}\prod_{i=1}^r \exp(v_i)^{mq_i}
\]
makes $Y_n(u)^m$ a nonconstant Laurent monomial times a nonzero
element of $K_{\exp}$. It is therefore transcendental over that
field. Two distinct rational values $ue^r,ue^s$, $r<s$,
are impossible since their ratio $e^{s-r}$ is transcendental.
\end{proof}

\begin{proposition}\label{prop:exceptional-density}
Without assuming \eqref{sch:real-input}, let $b$ count the indices
exceptional for $u$ in any interval of $N\ge1$ consecutive
nonnegative integers. Then
\[
  \binom b2\le 3(N-1),\qquad
  \binom b2\le 2(N-1)\quad\text{if $u$ is algebraic over $K_{\exp}$.}
\]
In the latter case let $b_{\rm abs}$ count only those indices in
the interval with $Y_n(u)$ algebraic over $\mathbb Q$. Then
\[
  \binom b2+\binom{b_{\rm abs}}2\le 2(N-1),
  \qquad\text{in particular}\qquad \binom{b_{\rm abs}}2\le N-1.
\]
\end{proposition}
\begin{proof}
We use Theorem~13(2)--(3) of Waldschmidt \cite[p.~147]{wald-density}
with two columns. Let $x_1,\ldots,x_d$ be complex numbers linearly independent over
$\mathbb Q$, and likewise $y_1,y_2$. Put
$\mathcal E_d=\{\exp(x_i y_j):1\le i\le d,\ j=1,2\}$.
The two cases we need are
\[
\begin{aligned}
 d=4 &\ \Longrightarrow\
 \operatorname{trdeg}_{\mathbb Q}\mathbb Q(x_1,\ldots,x_4,\mathcal E_4)\ge2,\\
 d=3 &\ \Longrightarrow\
 \operatorname{trdeg}_{\mathbb Q}\mathbb Q(x_1,x_2,x_3,y_1,y_2,\mathcal E_3)\ge2 .
\end{aligned}
\]
These are Tijdeman's Theorems~3 and~2, respectively
\cite[p.~146]{Tijdeman}. Only the second field includes the column
parameters among its specified generators.
Fix a difference $h>0$. For distinct indices $r_i$ such that both
$r_i$ and $r_i+h$ are exceptional, take $x_i=e^{r_i}$ and
$(y_1,y_2)=(u,ue^h)$. Transcendence of $e$ and $u\ne0$ give the
two linear independence conditions. Every element of $\mathcal E_d$
is algebraic over $K_{\exp}$, which contains the $x_i$ and has
transcendence degree one. Four such pairs contradict the first
inequality. If $u$ is algebraic over $K_{\exp}$, so are $y_1,y_2$,
and three pairs contradict the second.

For the last assertion use the Brownawell--Waldschmidt theorem
\cite{Brownawell,Wald73} in the form of
\cite[Theorem~13(4), p.~147]{wald-density}. For $d=2$, if the two
exponentials in the first row are algebraic over $\mathbb Q$, then
\[
 \operatorname{trdeg}_{\mathbb Q}
 \mathbb Q(x_1,x_2,y_1,y_2,\exp(x_2y_1),\exp(x_2y_2))\ge2 .
\]
If a pair of indices counted by $b_{\rm abs}$ has difference $h$,
put that pair in the first row. Even one \emph{other} exceptional
pair with the same difference would give a second row and make
every displayed generator algebraic over $K_{\exp}$. This contradicts
the inequality. Thus for each $h$ there are either at most two
exceptional pairs and no pair counted by $b_{\rm abs}$, or a single
pair counted in both ways. Sum over $1\le h<N$ and use
$b_{\rm abs}\le b$. Two rows known only to be algebraic over
$K_{\exp}$ do not supply the first-row hypothesis.
\end{proof}

Thus a single partial algorithm tests equality of rational functions
over $K_{\exp}$ at $Y_n(u)$ on a set of indices of density one,
including the case $u=1$ of the generators in Section~\ref{gw:local}.
After clearing nonzero denominators, return equality if the resulting
polynomial is formally zero. Otherwise refine rational enclosures
of its value until they exclude zero and return inequality. The test
terminates at every nonexceptional index without first identifying
those indices.

Suppose $u$ is algebraic over $K_{\exp}$. Among any four consecutive
indices at least one is nonexceptional, since otherwise the
difference one occurs three times. Hence a polynomial over
$K_{\exp}$ vanishing at all four values is identically zero.
For polynomials over $\mathbb Q$ three consecutive indices suffice,
by the same argument with $b_{\rm abs}$. For $u=1$ the four-index
assertion also follows from Tijdeman \cite[no.~2.2, p.~147]{Tijdeman}
with $t=e$ and $a=e^n$ for the first index $n$.

This gives a terminating procedure for finding a witness when a
formal identity fails. Clear denominators assumed nonzero at the
chosen points and check the coefficients of the difference. If
they all vanish, return the identity. Otherwise refine enclosures
at all four points in parallel (three for coefficients in $\mathbb Q$)
until one excludes zero. The procedure need never identify a
transcendental point in advance.

\section{Leading coefficients below the double exponential}
\label{sec:leading}

Write $\mathcal S=\{f\in\mathrm{Sk}:f<2^{2^x}\}$. For a nonzero ordinal
$\alpha$, let $\lead(\alpha)$ be the largest exponent in its Cantor normal
form. The ordinals needed in this section have two distinct levels of
coefficients. The ones we shall read belong to the \emph{exponent}
$\lambda_f=\lead(\rho(f))$. For $x\le f\in\mathcal S$ it has the form
\[
  \lambda_f=\omega^j c_j+\omega^{j-1}c_{j-1}+\cdots+c_0,
  \qquad c_j>0,\quad c_i\in\mathbb N_0.
\]
A missing power has coefficient zero.
In particular, reading the first $b$ positions means reading
$(c_j,\ldots,c_{\max(0,j-b+1)})$ in that order. 

\begin{theorem}\label{thm:leading}
From any pair of closed $E^+$ expressions of exponential depth at most
$h$, and any $M\ge2$, one can effectively construct two Skolem
functions $F,G$ in $\mathcal S$ such that $\lambda_F,\lambda_G$ both
have degree $j=2(h+M)$ in $\omega$. The tuples of their first $2h+3$ coefficients differ, and the tuple for $F$ is lexicographically smaller precisely
when the two input constants are equal.

Consequently, suppose an oracle, on input $x\le f\in\mathcal S$, gives
the degree $j$ and the leading $w(j)$ coefficient positions of
$\lambda_f$, where $w$ is any fixed computable nondecreasing unbounded
function with positive integer values. Two nonadaptive queries decide
equality of arbitrary closed $E^+$ expressions. The degree $j$ itself
is computable on the whole indicated domain.
\end{theorem}

\paragraph{Degree and growth.}
Put $B_0=x$, and, for $a\ge1$, put
$B_{2a-1}=2^{x^a}$ and $B_{2a}=x^{x^a}$. Dahn's Corollaries A and B
\cite{Dahn} and the elementary equality $\rho(x)=\omega$ give
\begin{equation}\label{eq:dahn}
                  \rho(B_i)=\omega^{\omega^i}\qquad(i\ge0).
\end{equation}
For $B_i\le f<B_{i+1}$, monotonicity of the rank and the two pure
powers in \eqref{eq:dahn} put $\lambda_f$ in
$[\omega^i,\omega^{i+1})$.

These intervals cover all nonconstant $f\in\mathcal S$, and their labels
can be computed from the terms. To see this, simplify unit powers
first. Constancy and the value of a constant are syntactically decidable
by positivity, and induction gives $f\ge x$ eventually for every
nonconstant term. Each remaining subterm of an input is eventually at
most the whole input, since addition, multiplication and nontrivial
powers dominate their operands eventually. If a surviving power had
exponent at least $2^x$, its base would eventually be at least $2$,
contradicting the bound on $f$. Every term below $2^x$ normalizes to a
polynomial in $\mathbb N_0[x]$: a nonconstant exponent at a nonunit base
would already give a subterm at least $2^x$. Consequently the input
normalizes effectively to $1,x,+,\cdot$ and $u\mapsto u^x$, by expanding
each polynomial exponent $\sum n_i x^i$ into its corresponding product
of iterated $x$th powers.

Assign the representatives $1$, $2$ (constants larger than one),
$B_0,B_1,\ldots$ in that order. On nonunit terms, sum and product take
the larger representative. The unit rules include $1+1=2$.
The operation $u\mapsto u^x$ fixes $1$, sends $2$ to $B_1$ and sends
$B_i$ to $B_{i+2}$. These rules preserve the two inequalities
$B\le u$ eventually and $\log u=O(\log B)$ for the assigned
representative $B>1$. For the representative $2$ this just says that
each fixed integer $m\ge2$ satisfies $2\le m$ and $\log m=O(\log 2)$.
Since $\log B_i=o(\log B_{i+1})$, the rules give
the unique growth interval and hence the degree $j$.

\paragraph{An ordinal product inside a growth interval.}
If $F,G,T\in\mathrm{Sk}$ and $G/(FT)\to+\infty$, then
\begin{equation}\label{eq:gap-product}
                       \rho(G)\ \ge\ \rho(F)\cdot\rho(T).
\end{equation}
For $t,s\in\mathrm{Sk}$ with $t<T$ and $s<F$, send $(t,s)$ to $Ft+s$.
These are the positive functions counted by the two ranks. The image lies below
$G$ since $t<T$, $s<F$ and $T\ge1$. On sufficiently large positive
integers any two distinct, ordered $t$'s differ by at least one.
Thus different $t$'s yield disjoint, ordered copies of the segment
below $F$, and the displayed inequality follows. Eventual order of
Skolem functions can equivalently be tested on the positive integers.

For $T=B_k$ and $\rho(F)>0$, ordinal multiplication in
\eqref{eq:gap-product} gives
\[
                 \lambda_G\ \ge\ \lambda_F+\omega^k.
\]
If $\lambda_F,\lambda_G$ have common degree $j\ge k$, the coefficients
at degrees $j,j-1,\ldots,k$ of $\lambda_G$ must therefore be
lexicographically greater than those of $\lambda_F$. Adding
$\omega^k$ increases the coefficient at degree $k$ and erases the
lower positions.

\begin{proof}[Proof of Theorem~\ref{thm:leading}]
We use Richardson's ratio construction \cite{Richardson,AJ} and keep track of the growth of its numerator and denominator. For each expression $t$ of depth at most $h$ construct a positive
fraction $N_t/D_t$ of normalized Skolem terms satisfying
\[
  N_t/D_t=t+O(x^{-1}),\qquad
  \log N_t,\log D_t=O(x^h\log x).
\]
We identify the expression with its real value on the right. Start
with $1/1$ and use the usual positive numerator and denominator
formulas for addition, multiplication and division. Each denominator
whose reciprocal is taken has a positive limit as a fraction.
To exponentiate a fraction $A/B$ converging to $t$ with the displayed
accuracy, use $(xB+A)^x/(xB)^x$. Its logarithm is
$x\log(1+A/(xB))=t+O(x^{-1})$. The new logarithms of numerator and
denominator are $O(x^{h+1}\log x)$, as required at the next depth.

For the inputs $s,t$ put $P=x^{x^h}$ (so $P=x$ when $h=0$), and form
\[
 f=PN_tD_s,\quad g=PN_sD_t,\quad
 \chi=\frac{f^2+g^2}{2fg}=1+\frac{(f-g)^2}{2fg}.
\]
We have $f/g=t/s+O(x^{-1})$.
When $s=t$, this gives $\log\chi=O(x^{-2})$.
When $s\ne t$, the same logarithm tends to
$c=\log(((t/s)+(s/t))/2)>0$.

Set $j=2(h+M)$, $k=2M-2$, and define
\[
     F=(f^2+g^2)^{x^M},\qquad G=B_k^2(2fg)^{x^M}.
\]
All four fraction factors take positive integer values on positive
integers, so $f,g\ge P$. It follows that $F,G\ge B_j$ eventually. Their
logarithms are $O(x^{h+M}\log x)$, so both lie strictly below
$B_{j+1}$ and hence below $2^{2^x}$. If $s=t$, then
\[
   \log\bigl(G/(FB_k)\bigr)
           =x^{M-1}\log x+O(x^{M-2})\longrightarrow+\infty .
\]
If $s\ne t$, then
$\log(F/(GB_k))=x^M\log\chi-3x^{M-1}\log x\sim c x^M$.
Thus \eqref{eq:gap-product}, applied in the appropriate orientation,
separates the tuples of coefficients down through degree $k$.
There are $j-k+1=2h+3$ such positions. Finally, for an oracle with
prescribed $w$, search for $M\ge2$ with $w(2(h+M))\ge2h+3$.
Both query terms are fixed before either answer is read.
\end{proof}

\paragraph{Scope of the converse.}
Comparing $F$ and $G$ themselves already decides the input equality.
The extra assertion is that a prescribed initial part of each
leading exponent suffices. Increasing $M$ moves the comparison to
higher degrees while keeping the width $2h+3$ fixed. We claim no
lower bound on the width needed by other constructions.

Consider the decision problem on triples $(F,G,k)$ with common degree
$j\ge k$ and with the promise that either $G/(FB_k)\to+\infty$ or
$F/(GB_k)\to+\infty$. Comparing the two tuples down through degree $k$
then gives exactly the eventual order of $F,G$. By Gurevi\v c's
comparison theorem \cite{Gurevic}, equality in $E^+$ decides this
promised comparison, and Theorem~\ref{thm:leading} gives the converse
reduction. An algorithm to return the actual integer coefficients on
arbitrary individual inputs would require a separate upper reduction.
For example, the theorem uses at most seven positions for a comparison
$q e^e=p$ with $p,q$ positive integers, independently of their size.
Under \eqref{sch:real-input}, Theorem~\ref{th:specialize} decides $Z_+$ directly,
so unrestricted oracle reducibility alone would allow zero queries. The width bound here concerns the displayed
construction of two terms and the comparison of their coefficient
tuples.
Section~\ref{sec:rankannouncement} records the numerical converse
for unbounded widths.

\section{Relations detected at the scale \texorpdfstring{$W$}{W}}\label{gw:local}
With $W$ from the introduction and the constants $Y_j$ from
Section~\ref{sec:unconditional-constants}, put
$\mathcal C=\mathbb N_0[Y_0,Y_1,\ldots]$.
Thus $Y_0=e$ and $Y_1=e^e$. An input for equality in $\mathcal C$
is a pair of finite polynomials in the displayed generators with
nonnegative integer coefficients. By taking their difference, one obtains the equivalent problem
of membership in the ideal
\[
 I=\{H\in\mathbb Z[Z_0,Z_1,\ldots]:H(Y_0,Y_1,\ldots)=0\}.
\]
We write $H(Y)$ for this evaluation. Under \eqref{sch:real-input},
Corollary~\ref{cor:generators} gives $I=(0)$, since every polynomial uses only finitely many
variables. The following reductions exhibit how the comparisons
record this ideal without using algebraic independence.

For $P(z)=\sum_{j\geq0}p_j z^j\in\mathbb N_0[z]$, define
\[
 T_P=\left(x\,x^x+\sum_j p_j(x+j)^x\right)^x,\qquad
 \psi_P=\frac{T_P}{W}
 =\left(1+\frac1x\sum_j p_j(1+j/x)^x\right)^x .
\]
Here $T_0=W$ and $\psi_0=1$. For a multi-index $\nu$ of finite support
put $P_\nu(z)=\sum_j\nu_jz^j$. The additive map from integer polynomials
to germs defined by
\[
 \mathcal L(Z^\nu)=\psi_{P_\nu}
\]
satisfies $\lim_{x\to\infty}\mathcal L(A)(x)=A(Y)$. For every nonzero
$A\in\mathbb N_0[Z_0,Z_1,\ldots]$, the function $W\mathcal L(A)$ is a
Skolem term and $W\leq W\mathcal L(A)<xW$ eventually. Its ratio to
$W$ tends to a finite positive limit. Every such comparison is made in the full Skolem order.

\paragraph{Square tests.}
\begin{theorem}\label{gw:singleclass}
Put
\[
 \mathcal N=\{A\in\mathbb Z[Z_0,Z_1,\ldots]:\mathcal L(A^2)<0
                         \text{ eventually}\}.
\]
Then $I=\{0\}\cup(\mathcal N-\mathcal N)$. Membership in $I$ reduces
uniformly to a computable finite list of nonadaptive membership tests
in $\mathcal N$. Each such test is one strict comparison of ranks
$\rho(W\mathcal L(B))$. Conversely, an equality oracle for $\mathcal C$
decides every comparison between ranks of this form.
\end{theorem}

The reduction does not use \eqref{sch:real-input}.
A relation $A(Y)=0$ with
$(DA)(Y)\ne0$ would yield a negative first-order term in
$\mathcal L(A^2)$ by Lemma~\ref{gw:square} below. Under \eqref{sch:real-input}, by
Corollary~\ref{cor:generators}, every nonzero $A$ gives a positive
limit $A(Y)^2$, and $0\notin\mathcal N$, so $\mathcal N$ is empty.
To express the test as a rank comparison, write
$A^2=B_+-B_-$ by separating its positive and negative integer
coefficients. The rank comparison representing $A\in\mathcal N$ is
\begin{equation}\label{gw:squarequery}
 \rho\bigl(W\mathcal L(1+B_+)\bigr)
   <\rho\bigl(W\mathcal L(1+B_-)\bigr).
\end{equation}
The added units ensure that both inputs are positive Skolem functions,
including when a part vanishes. Position in a well-order preserves and
reflects its strict comparison.

\begin{proposition}[Independence of the germs]\label{pr:germ-independence}
The $T_P$ are linearly independent over $\mathbb R[x]$. In particular
the $x^rT_P$ for distinct pairs $(r,P)$ are linearly independent over
$\mathbb R$.
\end{proposition}
\begin{proof}
We give a direct proof of the case of \cite[Corollary~1.3]{MS}
needed here and in Section~\ref{sec:projection}. It uses no
independence of the limiting constants.

First the functions $(x+j)^x$ for positive integers $j$ are
linearly independent over $\mathbb R[x]$. In a nonzero finite
relation take the least $j$ with nonzero polynomial coefficient.
By analyticity the relation holds on $x>-j$. Every larger shift
extends analytically to $-j$. With $h=x+j$, the selected term is
\[
            h^{k-j}u(h)\exp(h\log h),\qquad u(0)\ne0,
\]
where $u$ is analytic and $k$ is the order of its polynomial
coefficient at $-j$. If $k<j$ this is unbounded. Otherwise any
analytic extension would have order $k-j$, so division by
$h^{k-j}u(h)$ would extend $\exp(h\log h)$ analytically to zero.
Its derivative is unbounded there, a contradiction.

Now suppose $\sum_P A_P(x)T_P(x)=0$ for a finite family of
polynomials $A_P\in\mathbb R[x]$, taking missing coefficients
to be zero. The identity holds on $x>0$. Put
$B_P(x)=\sum_{j\ge1}p_j(x+j)^x$ and consider
\[
 F(x,t)=A_0(x)t^{1+x}+
       \sum_{P\ne0} A_P(x)\big((x+p_0)t+B_P(x)\big)^x.
\]
At $t=x^x$ the first term equals $A_0(x)(x\,x^x)^x$.
This treatment of $P=0$ makes $F$ real analytic near $(0,1)$,
since every other base is positive there. If $F(x,e^v)$ had
first nonzero homogeneous Taylor term $J_d(x,v)$, setting
$v=x\log x$ would give
\[
  0=x^d J_d(1,\log x)
         +O\big(x^{d+1}(1+|\log x|)^{d+1}\big).
\]
The nonzero polynomial $J_d(1,\cdot)$ cannot tend to zero at
$-\infty$. Hence $F=0$ near $(0,1)$ with $t$ free.

For distinct nonconstant $P,Q$, the ratios $B_P/(x+p_0)$ and
$B_Q/(x+q_0)$ are distinct as germs. Otherwise cross multiplication
and the translated-power result give
$(x+q_0)p_j=(x+p_0)q_j$ for every $j\ge1$. Thus the positive-degree
coefficients coincide and a nonzero one forces $p_0=q_0$.
The cross differences are analytic at zero, so the finitely many
ratios are pairwise distinct for all sufficiently small $x>0$.

Fix such an $x<1$, divide the identity by $t^x$ and put $s=1/t$.
Continue in $s$ from a neighbourhood of $1$ to $s>0$. Only
$A_0(x)/s$ can have a pole at zero, so $A_0(x)=0$. Each
nonconstant $P$ now contributes
$A_P(x)(x+p_0+B_P(x)s)^x$. Its base has a negative root, and
these roots are distinct. Continue to the nearest such root from
the right. Only the corresponding derivative can be unbounded
there, and it is unbounded unless $A_P(x)=0$, since $0<x<1$.
Remove that summand and repeat with the remaining roots.
Varying $x$ gives the polynomial identities $A_P=0$ for
nonconstant $P$ and for $P=0$. The remaining relation among
$(x+a)^x$, $a$ a positive integer, was settled above.
\end{proof}

\begin{lemma}\label{gw:square}
On $\mathbb Q[Z_0,\ldots,Z_m]$ let
$\displaystyle \mathsf{D}=\sum_{j=0}^m Z_0^j Z_j\,\partial/\partial Z_j$.
If $A(Y)=0$, then, for $w=1/x$,
\[
                 [w]\,\mathcal L(A^2)=-\bigl((\mathsf{D}A)(Y)\bigr)^2 .
\]
\end{lemma}
\begin{proof}
All the germs $\psi_P$ are analytic in $w$ in a neighborhood of zero.
The expansions of $\log(1+jw)/w$ and
$w^{-1}\log(1+w\sum p_j(1+jw)^{1/w})$ give
\[
 [w]\,\psi_P=-\tfrac12\exp(P(e))\left(P(e)^2+\sum_j j^2p_je^j\right).
\]
Put $\mathsf{D}_*=\sum_j e^j Z_j\partial/\partial Z_j$ and
$\mathsf{J}_*=\sum_j j^2 e^j Z_j\partial/\partial Z_j$, with $e^j$ treated as
constant coefficients. Linearity and the monomial calculation give
$[w]\mathcal L(A)=-\tfrac12((\mathsf{D}_*^2+\mathsf{J}_*)A)(Y)$. Apply the product rule
to $A^2$, use $A(Y)=0$, and observe that $(\mathsf{D}_*A)(Y)=(\mathsf{D}A)(Y)$.
\end{proof}

\begin{lemma}\label{gw:orderbound}
For each nonzero $H\in\mathbb Z[Z_0,\ldots,Z_m]$ one can compute a bound
$K$ such that $H,\mathsf{D}H,\ldots,\mathsf{D}^K H$ have no common positive real zero.
If $H$ has $s$ monomials, one possible bound is
\[
 K=s-1+\sum_{\nu\in\operatorname{supp} H}\nu_0
                          +\max(m-1,0)\binom{s}{2}.
\]
\end{lemma}
\begin{proof}
For $y=(y_0,\ldots,y_m)>0$, the integral curve of $\mathsf{D}$ starting at $y$,
parametrized by $z=\exp(t)$, has coordinates
\[
 y_0 z,\qquad y_j\exp\!\left(\frac{y_0^j}{j}(z^j-1)\right)
                   \quad(1\leq j\leq m).
\]
Up to a constant factor, the restricted monomials are $f_\nu(z)=z^{\nu_0}\exp(E_\nu(z))$, where
$E_\nu(z)=\sum_{j=1}^m\nu_j y_0^j z^j/j$. These $s$ analytic functions
are linearly independent. Indeed, group equal $E_\nu$ in a linear
combination. Within each group the powers of $z$ are distinct. As
$z\to+\infty$, the largest exponent polynomial with nonzero polynomial
coefficient dominates every smaller group. In particular the given
nonzero polynomial $H$ restricts to a nonzero analytic function on
each such curve.

Their Wronskian is therefore not identically zero. This uses the
standard Wronskian criterion for analytic functions, or follows by a
constant change of basis giving the Taylor germs distinct vanishing
orders and then taking the Vandermonde determinant of their lowest
terms. After removing the factor $\exp(\sum_\nu E_\nu)$, the
Wronskian is a polynomial of degree at most $K-(s-1)$: differentiating
a polynomial times $\exp(E_\nu)$ raises its polynomial degree by at
most $\max(m-1,0)$. If the restriction of $H$ has a zero of order
$b\ge s-1$ at $z=1$, replace one Wronskian column having nonzero
coefficient in $H$ by that restriction. The determinant changes by a
nonzero constant factor and vanishes to order at least $b-(s-1)$.
Thus $b\le K$. The change $z=\exp(t)$ preserves this order,
and derivatives in $t$ at zero are precisely $(\mathsf{D}^jH)(y)$.
\end{proof}

\begin{proof}[Proof of Theorem~\ref{gw:singleclass}]
For $A\in\mathcal N$, the constant Taylor coefficient of
$\mathcal L(A^2)$ is $A(Y)^2$. Negativity forces $A(Y)=0$, whence
$\mathcal N-\mathcal N\subseteq I$. Conversely let $0\ne H\in I$
and choose the least $k\ge1$ with $(\mathsf{D}^kH)(Y)\ne0$. Such a $k$ exists
by Lemma~\ref{gw:orderbound}. Set $A=\mathsf{D}^{k-1}H$. Both $A$ and $H+A$
vanish at $Y$ and have nonzero $\mathsf{D}$-derivative there. Indeed $H+A=2H$
if $k=1$, and $(\mathsf{D}H)(Y)=0$ if $k>1$. Lemma~\ref{gw:square}
puts both in $\mathcal N$, proving $H=(H+A)-A\in\mathcal N-\mathcal N$.
For any nonzero input $H$, test the following finite disjunction:
\[
  \bigvee_{0\le l<K}
      \bigl(\mathsf{D}^lH\in\mathcal N\ \land\ H+\mathsf{D}^lH\in\mathcal N\bigr).
\]
Both membership tests in each conjunction have the form
\eqref{gw:squarequery}. The bound $K$ and all the queries are obtained
before the first answer is read. If $K=0$, $H$ is a single monomial
independent of $Z_0$ with nonzero coefficient. Its value at $Y$ is
nonzero, and the empty disjunction returns false.

It remains to compute an arbitrary comparison of the designated rank
family from equality in $\mathcal C$. By the linear independence
proved above, a vanishing finite real linear combination of the
$T_P$ has all coefficients zero.
Thus $\mathcal L(B)-\mathcal L(C)$ is identically zero precisely when
$B=C$ formally. For this comparison procedure one could also test
identity of the two Skolem terms directly by Richardson's algorithm
\cite{Richardson}. The independence statement will be used in
Section~\ref{sec:projection} to count distinct presentations.
Once the germs are known to differ, compare their Taylor coefficients
until the first difference. For each integer index $n\ge0$, direct expansion of the two
logarithms gives
$[w^n]\psi_P\in \exp(P(e))\mathbb Q[e]$ effectively: the inner
$(1+jw)^{1/w}$ belongs to $e^j\mathbb Q[[w]]$, and after removing its
constant factor the outer exponential is the exponential of a series
with zero constant coefficient and coefficients in $\mathbb Q[e]$.
Each signed coefficient test can be cleared of rational denominators
and split into two nonnegative polynomials in the $Y_j$. Equality in
$\mathcal C$ decides vanishing. Rational approximation determines the
sign of the first nonzero coefficient. Since $w$ tends to zero through
positive reals, this sign gives the required comparison.
\end{proof}

\begin{corollary}\label{gw:heightone}
For any nonzero formal polynomial $H\in\mathbb Q[Z_0,Z_1]$, at most one
comparison of the form \eqref{gw:squarequery}, computable from its
coefficients, decides whether $H(e,e^e)=0$. In particular, if
$p,q$ are positive integers then
\[
 e^e=p/q
 \quad\Longleftrightarrow\quad
 \rho\bigl(W(q^2\psi_{2z}+p^2)\bigr)
       <\rho\bigl(2pqW\psi_z\bigr).
\]
\end{corollary}
\begin{proof}
Treat a nonzero constant directly, and otherwise take the squarefree
part of $H$ over $\mathbb Q$ and clear its rational denominators.
Write the resulting polynomial as $G$. Set $y=(e,e^e)$. If $G(y)=0$,
the prime ideal of rational polynomial relations at $y$ has height one:
the ambient polynomial ring has two generators and $e$ is transcendental.
It is therefore generated by an irreducible factor $g$ of $G$. Write
$G=gB$. Squarefreeness gives $B(y)\ne0$. If $g$ divided $\mathsf{D}g$, the
ideal $(g)$ would be stable under $\mathsf{D}$, and all derivatives $\mathsf{D}^i g$
would vanish at $y$, contradicting Lemma~\ref{gw:orderbound}.
Thus $(\mathsf{D}g)(y)\ne0$ and $(\mathsf{D}G)(y)\ne0$. Lemma~\ref{gw:square} now gives
$\mathcal L(G^2)<0$ whenever $G(y)=0$. Otherwise its limit is the
strictly positive number $G(y)^2$. This proves the first assertion.

For $G=qZ_1-p$, the difference between the two displayed Skolem
terms divided by $W$ has limit $(q e^e-p)^2$. If this is zero, its
first-order coefficient at $1/x$ equals $-p^2e^2$. The ordering is therefore strict in both cases.
\end{proof}

\section{Fixed-coefficient fibres and polynomial multiples of the endpoint}
\label{sec:projection}
Write \(X=x^x\) and \(X_*=X^x\), so the scale \(W\) of Section~\ref{gw:local} is \(X_*X\).
In this section \(\mathcal S_W\) consists of all positive Skolem functions
\(f\) such that \(f\leq x^mW\) eventually for some nonnegative integer
\(m\). Let \(\mathcal A\) consist of zero and all finite sums of
\(x^r\psi_P\), with nonnegative integer coefficients and \(r\in\mathbb
N_0\). Call a germ \(\epsilon\) flat if
\(\epsilon=o(x^{-n})\) for every \(n\in\mathbb N_0\).

\begin{proposition}\label{pr:projection}
There is a unique map \(p:\mathcal S_W\longrightarrow\mathcal A\) for
which \(f/W-p(f)\) is flat. This difference is nonnegative. Every
nonzero \(a\in\mathcal A\) occurs, and \(Wa\) is the least element of
\(p^{-1}(a)\). The zero fibre is \(\{f:f<W\}\).
The fibres are convex and ordered as their indices in \(\mathcal A\).
Each nonzero fibre contains a copy of the complete initial segment
below \(W\).
\end{proposition}
\begin{proof}
Every member of the segment under consideration is below $2^{2^x}$.
The normalization in Section~\ref{sec:leading} therefore applies.
A polynomially bounded positive Skolem term reduces to a polynomial
with nonnegative integer coefficients. Distributing products gives
\(f\) as a finite sum of \(x^r A^x\), allowing multiplicities and
\(A=1\). Apply the same expansion to each \(A\).

The upper bound on \(f\) gives \(A\leq 2xX\) eventually.
For any summand \(x^sB^x\) of \(A\) it follows that
\(B\leq x+O(\log x)\), by taking the \(x\)-th root.
Thus \(B\) is a positive integer or \(x+b\), \(b\in\mathbb N_0\).
Collecting terms gives
\[
 A=q+\sum_b P_b(x)(x+b)^x ,
\]
where \(q\) is a finite sum \(x^s n^x\) and \(q/X\) is flat.
Write \(p_{b,i}=[x^i]P_b\). The sharper bound
\(A/(xX)\leq x^{m/x}=1+o(1)\) gives \(\deg P_b\leq1\)
and \(\sum_b p_{b,1}e^b\leq1\). If a linear term occurs, its
only possible coefficient is \(p_{0,1}=1\). With \(P(z)=\sum_b
p_{b,0}z^b\), the corresponding contribution \(x^r A^x/W\)
is \(x^r\psi_P\) plus a nonnegative flat error: adding \(q\) to
the base changes its \(x\)-th power by a relative factor
\(1+O(q/X)\). If no linear term occurs, \(A=O(X)\);
then \(x^rA^x/W\) itself is nonnegative and flat.

This constructs \(p\). Each \(a\in\mathcal A\) is meromorphic in
\(1/x\) at zero, because each \(\psi_P\) is analytic there. The
difference of unequal such germs has a nonzero leading Laurent
coefficient. Uniqueness, convexity and the asserted order follow.
Since each \(T_P=W\psi_P\) is a Skolem term, \(Wa\) realizes every
positive index. Positive indices are at least \(1\), and a flat
ratio is eventually less than \(1\). Finally \(t/W\) is flat
for every \(t<W\) by the zero-fibre assertion. Thus \(t\mapsto Wa+t\)
embeds the complete segment below \(W\) into the fibre of \(a\).
\end{proof}

For the intrinsic order on \(\mathcal A\), let
\(\iota(a)=\ot\{b\in\mathcal A:b<a\}\).
For \(U\in\mathcal P=\mathbb N_0[Z_0,Z_1,\ldots]\) put
\(a_U=\mathcal L(U)\) and \(c_U=U(Y)\), with \(a_0=c_0=0\).
Proposition~\ref{pr:projection} determines \(p(f)\) as a germ
by its Laurent expansion. It also has a unique presentation
\(\sum_r x^r a_{U_r}\), where \(U_r\in\mathcal P\) and only finitely
many \(U_r\) are nonzero. Indeed, multiplying two equal presentations
by $W$ and subtracting gives a linear relation among the $x^rT_P$.
Proposition~\ref{pr:germ-independence} shows that all its coefficients vanish.
For a nonzero index we call the largest \(r\) with \(U_r\ne0\) its
\emph{exterior degree}. Equivalently it is the unique \(r\) for which
the index divided by \(x^r\) has a positive finite limit.
We assign degree \(-\infty\) to zero.
At fixed \(r\), dividing by \(x^rW\) and taking limits gives the
weights \(\exp(P(e))\).
These weights correspond to distinct formal monomials in the
$Y_j$. Under \eqref{sch:real-input} they are linearly independent over $\mathbb Q$
by Corollary~\ref{cor:generators}. The next two results use only
the uniqueness of the germ presentations.

\begin{proposition}\label{pr:bounded-linear}
The bounded indices \(a_U\), including zero, have order type \(\omega\).
For each realized slope \(c>0\), the indices
\(xa_V+a_B\) with \(c_V=c\) form a convex block of order type \(\omega\).
For \(c_U>0\) and \(k\in\mathbb N_0\), define
\[
 d(c)=\#\{c_V:c_V<c\},\qquad
 R_U(k)=\#\{(V,B):c_V=c_U,\ xa_V+a_B<xa_U+k\}.
\]
The count \(d(c)\) includes \(c_0=0\) for every \(c>0\). Then
\(\iota(xa_U+k)=\omega d(c_U)+R_U(k)\).
\end{proposition}
\begin{proof}
For every finite \(t\) only finitely many \(U\) have \(c_U\leq t\).
Indeed \(\exp(P(e))\leq t\) bounds the degree and coefficients of a
nonzero \(P\), and \(t\) bounds every multiplicity. Thus a bounded
index has finitely many predecessors, while the integer indices are
unbounded. In the linear row, order is first by slope. For a fixed
slope \(c\) there are finitely many possible \(V\). Write
\(a_V=c+\beta_V/x+O(x^{-2})\). A predecessor \(xa_V+a_B\)
of \(xa_U+a_D\) \emph{of the same slope} must satisfy
\(c_B+\beta_V\leq c_D+\beta_U\), leaving only finitely many
\(B\). Adding a nonnegative integer to any index gives infinitely many
in its block. All indices of higher exterior degree lie above the
linear ones. Counting the bounded row as the block indexed by slope
zero proves the formula.
\end{proof}

\begin{lemma}[Counting labelled sums]\label{lem:labelled-sums}
Let \(D\subset(0,\infty)\) have finite intersection with every
interval \((0,R]\). For each \(d\in D\) and \(j\in\mathbb N_0\),
let \(L_{d,j}\) be a finite list of real analytic germs \(u\) at
zero with \(u(0)>0\). Distinct entries may carry the same germ.
Consider all finite sums, including zero, of terms
\[
             d^x x^j u(1/x), \qquad u\in L_{d,j},
\]
with arbitrary nonnegative integer multiplicities. In eventual
order the distinct sums have type at most \(\omega^{\omega^2}\).
Each sum has only finitely many representations as a multiset of
list entries labelled by rate, degree and position in the list.
\end{lemma}
\begin{proof}
Fix one rate \(d\), divide by \(d^x\) and first allow only \(j\le M\).
Read the Laurent coefficients of \(x^M,x^{M-1},\ldots,1\) in order.
Fixing the coefficients above degree \(j\) leaves only finitely
many choices for the entries of higher degree, with multiplicity.
This holds initially for \(j=M\). For each such choice the coefficient
at \(x^j\) is
\[
             b+\sum_{u\in L_{d,j}}m_u u(0),
\]
where the real number \(b\) is already fixed. Coefficients below
degree \(j\) play no role here. An upper bound on this expression
bounds every \(m_u\), by positivity. This proves the induction and
shows that, over any fixed prefix, the next coefficient has order
type at most \(\omega\).

Once the constant coefficient is fixed as well, only finitely many
multisets remain. Negative powers of \(x\) may distinguish their
germs, giving a finite ordered set. Thus over a fixed prefix down
to degree one, the order type is at most \(\omega\), a sum of
finite blocks over the possible constant coefficients. Summing
successively over the remaining degrees gives at most
\(\omega^{M+1}\). Positivity at the highest occupied degree makes
these bounded-degree sets initial segments. Their union has type
at most \(\omega^\omega\), and every germ determines its highest
occupied degree unless it is zero, which has only the empty representation.

At the greatest rate \(d\) where two sums differ as germs, the
difference at that rate is asymptotic to \(C d^x x^k\) for some
\(C\ne0\) and \(k\in\mathbb Z\), by the Laurent expansion. It dominates
every smaller rate in either sum. Thus the germ at each rate is
determined uniquely, and positivity precludes extraneous occupied
rates. Finiteness of representations now follows from the one-rate
case. The rates have order type at most \(\omega\). Sums using only
the first \(\ell\) rates form an initial segment, ordered
lexicographically from the greatest rate down. Their type is at
most \((\omega^\omega)^\ell\). Taking the supremum gives
\((\omega^\omega)^\omega=\omega^{\omega^2}\).
\end{proof}

\begin{theorem}\label{th:fixed-fibre}
Put \(\gamma=\omega^{\omega^2}\), \(\Omega=\omega^{\omega^4}\),
\(\eta=\omega^4+\omega^2\cdot2\) and \(\Delta=\Omega\gamma^2=\omega^\eta\).
Then every fibre of \(p\), including the zero fibre, has order type
\(\Delta\). For every nonzero \(a\in\mathcal A\),
\begin{equation}\label{eq:fibre-transfer}
 \rho(Wa)=\sum_{b\in\mathcal A,\ b<a}\ot(p^{-1}(b))
         =\Delta\cdot\iota(a).
\end{equation}
\end{theorem}
\begin{proof}
Recall \(X=x^x\), \(X_*=X^x\) and \(W=X_*X\).
Dahn's endpoint formulas \cite[Corollary~B, p.~716]{Dahn} give
\(\rho(X)=\gamma\) and \(\rho(X_*)=\Omega\).
Adjoining zero to either cut preserves its type.
We exhibit two successive choices of type at most \(\gamma\) in
each fibre, followed by a finite union of translates of the cut
below \(X_*\). We then realize the resulting bound in the zero fibre.

\smallskip
\noindent\emph{Three coefficients.}
By Proposition~\ref{pr:projection} each outer summand has the form
\(x^r(A_*+q)^x\), where \(A_*=\sum_b P_b(x)(x+b)^x\) and \(q\)
is a finite sum of \(x^j n^x\) with \(n\ge1\), possibly empty.
Collect all summands with \(A_*=0\) in \(t\). Then
\(\log(1+t)=O(x^2)\), so \(t<X_*\). Conversely every positive
\(t<X_*\) has this bound, since \(A_*>0\) implies \(A_*\ge X\).

For \(A_*>0\), let \(s=\max_{P_b\ne0}\deg P_b\in\{0,1\}\) and put
\[
 \phi=\frac{A_*}{x^s X},\qquad \Psi=x^r\phi^x,\qquad
 \vartheta=\frac{q}{x^s\phi}.
\]
The function \(\phi\) is analytic in \(1/x\) at zero, with limit
\(c>0\). Thus \(\Psi=c^x x^r u(1/x)\), where
\(u(1/x)=\exp(x\log(\phi/c))\) is analytic there and \(u(0)>0\).
Dividing the summand by \(X_*\) gives \(X^s\Psi(1+\vartheta/X)^x\).
Write \(C_1,C_0,C_{-1}\) for the column sums in the following table.
\[
\begin{array}{c|ccc}
 & X^1 & X^0 & X^{-1}\\ \hline
 s=0 &0&\Psi& x\Psi\vartheta\\
 s=1 &\Psi&x\Psi\vartheta&\binom{x}{2}\Psi\vartheta^2
\end{array}
\]
Indeed \(\vartheta=O(\exp(Cx))\) for some \(C\), and Taylor's formula
through degree \(s+1\) for \((1+z)^x\) has error at most
\(e^{xz}(xz)^{s+2}/(s+2)!\) for \(z=\vartheta/X\) and large \(x\).
Since \(t/X_*=\exp(O(x^2)-x^2\log x)\) when \(t>0\), this gives
\[
  f/X_*=XC_1+C_0+X^{-1}C_{-1}+O(X^{-2}\exp(C'x))
\]
for some \(C'\) depending on the presentation. Each coefficient is
a finite sum of exponential rates times meromorphic germs in \(1/x\).
At the first unequal coefficient, a difference is asymptotic to
\(C'' d^x x^k\) with \(C''\ne0\), \(d>0\) and \(k\in\mathbb Z\).
As \(X\) dominates every fixed exponential rate, its sign decides the
comparison. In particular the triple is intrinsic, and the sets with
fixed successive coefficients are convex.

\smallskip
\noindent\emph{Fixing \(C_1\) and counting \(C_0\).}
For \(s=1\) we have \(A_*=xX+\sum_b p_b(x+b)^x\) and
\(\Psi=x^r\psi_P\), with \(P(z)=\sum_b p_b z^b\).
Thus \(C_1=p(f)\). Fixing the fibre fixes the multiset of
pairs \((r,P)\) for these summands by
Proposition~\ref{pr:germ-independence}. Number its occurrences
separately, even for equal pairs.

The \(s=0\) terms in \(C_0\) are \(\Psi\), with rate
\(c=\sum_b P_b e^b\), since the \(P_b\) are constants.
Bounding \(c\) bounds all occupied \(b\) and all \(P_b\).
At each rate and degree \(r\) there are therefore finitely many
entries, labelled by the corresponding \(A_*\).
For \(s=1\), the term \(x\Psi\vartheta=\Psi q/\phi\) contributes
\(n^x x^{r+j}\psi_P/\phi\) per monomial \(x^j n^x\) of \(q\).
Label this entry by the numbered occurrence. At fixed rate \(n\)
and degree \(r+j\), each occurrence allows at most one \(j\).
Combine the two finite lists at each rate and degree, retaining the
distinction between the two kinds of terms. Both analytic factors
have positive limits. Lemma~\ref{lem:labelled-sums} gives type at
most \(\gamma\) for \(C_0\). For any prescribed \(C_0\), each
labelled representation specifies the multiset of \(s=0\) pairs
\((r,A_*)\) and all \(s=1\) perturbations \(q\), with an empty
list at an occurrence giving \(q=0\). Only finitely many such
choices remain.

\smallskip
\noindent\emph{Counting \(C_{-1}\) at fixed \(C_1,C_0\).}
For each remaining choice, number its \(s=0\) occurrences.
In \(x\Psi q/\phi\), a monomial \(x^j n^x\) of \(q\) gives
rate \(cn\), degree \(r+j+1\) and analytic factor \(u(1/x)/\phi\).
For a fixed occurrence the rate and degree determine \(n,j\).
There are only finitely many \(c\)'s across the choices and each is
positive, so only finitely many rates \(cn\) lie below any bound.

For each choice the \(s=1\) terms give a fixed offset. Expanding
\(q^2\) in \(\binom{x}{2}\Psi q^2/(x^2\phi^2)\) expresses it as
a finite sum of allowed terms, since
\(\binom{x}{2}/x^2=(1-1/x)/2\) has positive limit.
Adjoin these entries to the lists for the free perturbations and
take the union of the lists over all choices. Label each entry by
the choice, the occurrence and whether it belongs to the offset.
Each list is still finite. The monoid in
Lemma~\ref{lem:labelled-sums} now allows even mixtures of different
choices and arbitrary multiplicities in the offsets. Every actual
third coefficient belongs to this larger monoid, so the bound
\(\gamma\) applies. For a fixed value of \(C_{-1}\), retain the
finitely many representations compatible with a single choice and
its prescribed offset. Given this choice and representation, each
remaining \(q\) is recovered from the entries at its occurrence.
This also covers the empty representation, which can occur for
only finitely many choices.

\smallskip
\noindent\emph{The tails.}
Each triple therefore leaves only finitely many possible sums
\(S_1,\ldots,S_\ell\) of the original summands with \(A_*>0\).
All functions with this triple lie in the union of the sets
\(V_i=\{S_i+t:0\le t<X_*\}\), with \(t\) a Skolem function or zero.
Each has type \(\Omega\). For a point \(y\) of the union let
\(\alpha_i(y)=\ot\{v\in V_i:v<y\}\). The natural sum
\(\alpha_1(y)\oplus\cdots\oplus\alpha_\ell(y)\), formed by adding
coefficients of equal powers in Cantor normal form, is strictly
increasing in \(y\). Indeed, for \(y<z\) every coordinate is
nondecreasing and one increases since \(y\) belongs to some \(V_i\).
At least one coordinate is strictly below \(\Omega\), with the rest
at most \(\Omega\). Since \(\Omega\) is a power of \(\omega\), the
natural sum is strictly below \(\Omega\ell\). This proves the upper
bound \(\Omega\ell\) for the triple, even if the translates overlap.
The integer \(\ell\) may vary, so we use the uniform bound
\(\Omega\omega\). Summing first over \(C_{-1}\) and then over \(C_0\)
gives the fibre bound
\[
          (\Omega\omega)\gamma\gamma=\Omega\gamma^2,
          \qquad \omega\gamma=\omega^{1+\omega^2}=\gamma.
\]

\smallskip
\noindent\emph{Attaining the bound.}
In the zero fibre take
\[
 X_* h+(X+q)^x+t,\qquad 0\le h,q<X,\qquad 0\le t<X_*,
\]
where \(h,q,t\) are Skolem functions or zero.
Each positive \(h,q<X\) is a finite sum of \(x^j n^x\), since
a nonconstant base in an \(x\)-power would contribute at least
\(X\). After division by \(X_*\) the first three coefficients
are \(0,h+1,xq\). Thus all these functions lie below \(W\) and
are ordered lexicographically by \(h,q,t\), giving
\(\Omega\gamma^2\). Proposition~\ref{pr:projection} embeds the
zero fibre into every positive fibre by translation.
By that proposition, \(Wa\) is least in its fibre,
and its predecessors form precisely the ordered sum of the earlier
fibres, all in \(\mathcal S_W\). Summing their common type proves
\eqref{eq:fibre-transfer}.
\end{proof}

\begin{corollary}\label{cor:W-polynomial}
For every \(r\in\mathbb N_0\),
\[
 \rho(x^rW)=\Delta\omega^r,\qquad
 \rho(2^xW)=\Delta\omega^\omega .
\]
\end{corollary}
\begin{proof}
Let \(\mathcal A_{<r}\) consist of zero and the indices of degree
strictly below \(r\). It has type \(\omega^r\). The case \(r=0\)
gives the singleton \(\{0\}\); the case \(r=1\) is
Proposition~\ref{pr:bounded-linear}. For the induction, at exterior
degree \(r\ge1\) fix a positive leading scalar \(c\).
There are finitely many presentations \(U\) of \(c\).
Each set \(x^r a_U+\mathcal A_{<r}\) has type \(\omega^r\),
and is cofinal in their union since any two \(x^ra_U\) with this
scalar differ by \(O(x^{r-1})\) and integer multiples of \(x^{r-1}\)
are available. A proper initial segment of the union meets each of
its finitely many constituent sets in a proper initial segment of
type less than \(\omega^r\). Its type is at most the natural sum of
these finitely many ordinals, still below \(\omega^r\).
Indeed the natural sum of the positions in the constituent sets
strictly increases along a finite merge when positions count the
order types of the points up to and including the current element.
Thus each positive slope block has type \(\omega^r\). Their slopes
form a locally finite infinite set, whence
\(\ot(\mathcal A_{<r+1})=\omega^{r+1}\).
The least degree-\(r\) index is \(x^r\), since every \(\psi_P\ge1\).
Theorem~\ref{th:fixed-fibre} yields the first formula.

For the second, \(\mathcal S_W\) is exactly the segment below \(2^xW\).
One inclusion follows from \(x^r<2^x\) eventually. Conversely if
\(f<2^xW\), every base \(A\) in its expansion satisfies
\(A<2xX\). The proof of Proposition~\ref{pr:projection} again
gives \(A=q+\sum_b P_b(x)(x+b)^x\) with degrees at most one.
Here the slope \(\sum_b[x]P_b\,e^b\) is at most two. Since \(e>2\),
a positive slope must be one or two and uses only \(b=0\). Slope
two forces \(A\ge 2xX\), so only slope one survives. The resulting
terms have size at most a polynomial multiple of \(W\). The thresholds
\(x^rW\) are therefore cofinal in this segment, giving the second
formula by ordinal continuity.
\end{proof}

\paragraph{A finite coefficient at \(e^e\).}
The term \(T=T_z=(x\,x^x+(x+1)^x)^x\) from the introduction has
limiting ratio \(T/W\to e^e\). A bounded index is a sum of the
\(\psi_P\), with scalar the corresponding sum of weights \(\exp(P(e))\).
The only individual weights strictly below \(e^e\) are \(1,e,e^2\):
a nonconstant \(P\in\mathbb N_0[z]\) has \(P(e)\ge e\), with equality
only for \(P=z\). Transcendence of \(e\) distinguishes the triples
\(a+be+ce^2\). The entries below count the integers \(a\ge0\) for which
\(a+be+ce^2<e^e\). An empty entry denotes zero choices.
\begin{center}
\begin{tabular}{c|rrrrrr|r}
 \(c\) & \(b=0\) & \(b=1\) & \(b=2\) & \(b=3\) & \(b=4\) & \(b=5\) & Total\\
 \hline
 \(0\) & 16 & 13 & 10 & 7 & 5 & 2 & 53\\
 \(1\) &  8 &  6 &  3 &   &   &   & 17\\
 \(2\) &  1 &    &    &   &   &   &  1
\end{tabular}
\end{center}
For a rational certificate put \(Q_{16}(t)=\sum_{j=0}^{16}t^j/j!\). For
\(0<t<18\), the Taylor series gives
\(Q_{16}(t)<e^t<Q_{16}(t)+t^{17}/(17!(1-t/18))\). Evaluation at \(1\) gives
\(2.71828182<e<2.71828183\); evaluation at the two rational endpoints
gives \(15.1542<e^e<15.1543\). These enclosures certify every entry,
exclude equality even in the closest case \(e^e<7+3e\), and show that
\(3e^2>e^e\) and \(6e>e^e\). Thus the sole presentation of \(e^e\)
is the atom \(P=z\), and \(53+17+1=71\) bounded indices precede
\(\psi_z\), including zero. Theorem~\ref{th:fixed-fibre} now gives
\(\rho(T)=\Delta\cdot71\), as also recorded in \cite[Corollary~18.5, (52)]{companion}.
Appendix~\ref{app:counts} gives the corresponding counts for $2T$, $3T$ and $4T$.

More generally, an equality oracle for $\mathcal C$ computes the
absolute rank of every $Wa_U$ with $U\ne0$. Indeed a rational upper
bound for $c_U$ yields a finite list containing all presentations of
bounded indices below $a_U$. The procedure in Theorem~\ref{gw:singleclass}
compares each with $a_U$. Their number is $\iota(a_U)$, so
Theorem~\ref{th:fixed-fibre} gives the required rank.

\subsection{Exact multiplicity and a finite coefficient}\label{sec:mult}
For \(c\in\mathcal C\), let \(M(c)=\#\{V\in\mathcal P:c_V=c\}\).
For real \(t\ge1\) denote the number of formal presentations through \(t\)
by \(N_{\mathrm{pres}}(t)=\#\{B\in\mathcal P:c_B\le t\}\), including the
zero polynomial.
We use the intrinsic coefficient \(R_U(k)\) of Proposition~\ref{pr:bounded-linear}.
\begin{corollary}\label{cor:exactreading}
Assume \eqref{sch:real-input}. For every $U\ne0$ and integer $k\ge1$,
\[
 M(c_U)=1,\qquad R_U(k)=N_{\mathrm{pres}}(k)-1,
\]
\[
 \rho\bigl(W(xa_U+k)\bigr)=
 \omega^{\eta+1}d(c_U)+\omega^\eta\bigl(N_{\mathrm{pres}}(k)-1\bigr).
\]
\end{corollary}
\begin{proof}
By Corollary~\ref{cor:generators}, $c_V=c_U$ forces $V=U$.
The remaining comparison is $a_B<k$. Its limit $c_B$ decides
the comparison unless $c_B=k$, in which case $B$ is the constant
polynomial $k$ and $a_B=k$. Thus exactly the presentations strictly
below $k$ contribute. Apply Proposition~\ref{pr:bounded-linear}
and Theorem~\ref{th:fixed-fibre}.
\end{proof}

\paragraph{Recovery without algebraic independence.}
We first prove the boundary estimate needed for multiplicity recovery
and for Section~\ref{sec:counts}. Equal weights with different labels
are counted separately.

\begin{lemma}[Weighted boundary estimate]\label{lem:boundary}
For a locally finite list of weights \(b\geq1\) containing a distinguished unit
weight, let \(A(u)\) be the number of weight types at most \(u\)
and \(G(u)\) the number of exponent vectors of weight at most \(u\).
If \(0<k<u\), then
\begin{equation}\label{eq:weight-shell}
 (G(u)-G(u-k))(u-k)
 \ \leq\ 2G(u)A(u)(\lfloor k\rfloor+1).
\end{equation}
\end{lemma}
\begin{proof}
From any vector of weight \(w\in(u-k,u]\) choose an occupied
type \(b\), remove \(r\) copies of that type, \(1\leq r\leq\nu_b\),
and add \(j\) copies of the distinguished unit, \(0\leq j<\lfloor b\rfloor\).
This gives at least \(\sum_b\nu_b\lfloor b\rfloor\geq w/2\) labelled moves.
For a fixed image and fixed type \(b\), the possible losses \(rb-j\)
lie in an interval of length \(k\). Within each block of fixed $r$
the spacing is one, and the gap to the next block is
$b-\lfloor b\rfloor+1\ge1$. The image and $(b,r,j)$ recover the
source, even when $b$ is the distinguished unit. Counting moves gives
the stated bound.
\end{proof}

\begin{theorem}\label{th:mult}
There is a positive computable integer function \(\widehat N(k)\), independent of \(U\),
such that for each \(U\ne0\) one can compute a threshold \(k_0(U)\) satisfying
\[
 M(c_U)=\left\lfloor R_U(k)/\widehat N(k)+\tfrac12\right\rfloor
 \quad(k\ge k_0(U)),\qquad \lim_{k\to\infty}R_U(k)/\widehat N(k)=M(c_U).
\]
\end{theorem}
\begin{proof}
For $P\in\mathbb N_0[z]$ the monomial weight
$s_P=\exp(P(e))$ satisfies $s_P\ge2^{P(2)}$. Thus all presentations
of value at most $t$ occur on the finite, computable list
\[
  \mathcal B(t)=\{(n_P):\ n_P\in\mathbb N_0,\ 
                       \textstyle\sum_P n_P2^{P(2)}\le t\}.
\]
We use integer $t$ for all enumerations. The number of possible
monomial types is bounded by $C(\lfloor\log_2 t\rfloor)$, where
\[
 C(m)=\#\{P:P(2)\le m\},\qquad
 C(0)=1,\quad C(m)=C(m-1)+C(\lfloor m/2\rfloor)\quad(m\ge1).
\]
Indeed, for $P(2)=m$ the constant term of $P(z)=a+zQ(z)$
is forced once $Q(2)\le m/2$ is given. Hence $C(m+1)\le2C(m)$,
and $C(m)\le(m+1)^{1+\lfloor\log_2m\rfloor}=2^{o(m)}$ for $m\ge1$.

Choose an integer $t_0>c_U$ by rational approximation. On
$\mathcal B(t_0)$ discard any $V$ for which a fixed finite
round of rational interval comparisons separates $c_V$ from $c_U$.
Let $M_0$ be the number left. Compute rational enclosures for
$\beta_V=[1/x]a_V$ for these candidates and take an integer $b\ge1$
strictly larger than every $|\beta_V-\beta_U|$ on this list.
After cancellation of the common slope in $xa_V+a_B-(xa_U+k)$,
the constant coefficient is $\beta_V-\beta_U+c_B-k$. Thus for $k>b$,
writing $M=M(c_U)$, we have
\[
 M N_{\mathrm{pres}}(k-b)\le R_U(k)\le M N_{\mathrm{pres}}(k+b).
\]

For each integer $k\ge1$ choose, by a fixed rational approximation
procedure, an upper bound for each $s_P$ in $\mathcal B(k)$
with error at most $1/(2k)$, keeping $s_0=1$ exact. Let $\widehat N(k)$ count the presentations
whose sum with these rounded weights is at most $k$. This counts
zero. A presentation of value at most $k-1$ contains at most $k-1$
atoms. Hence $N_{\mathrm{pres}}(k-1)\le \widehat N(k)\le N_{\mathrm{pres}}(k)$
for $k\ge2$.

Now apply Lemma~\ref{lem:boundary} to the weights $s_P$, including
$s_0=1$, at $u=k+b$ with width $2b$. Put
\[
 \epsilon_k=\frac{2(2b+1)C(\lfloor\log_2(k+b)\rfloor)}{k-b}.
\]
Then $\epsilon_k\to0$, and whenever $\epsilon_k<1$ we have
\[
 (1-\epsilon_k)M\le R_U(k)/\widehat N(k)\le M/(1-\epsilon_k).
\]
For a uniform threshold take the first $m\ge1$ with
\[
 2^m\ge b+2,\qquad
 2(2M_0+1)(2b+1)C(m)<2^m-2b ,
\]
and set $k_0(U)=2^m-b$. Such an $m$ exists by the bound on $C(m)$.
The strict inequality persists at every larger $m$ by
$C(m+1)\le2C(m)$. For every $k\ge k_0(U)$ it gives
$\epsilon_k<1/(2M_0+1)$, so the error is at most
$M_0\epsilon_k/(1-\epsilon_k)<1/2$. This proves both assertions.
\end{proof}

\paragraph{Testing smaller cutoffs.}
The threshold ensures termination and can still be large. For a trial
$k>b$ bound $N_{\mathrm{pres}}(k-b)$ from below by $N_k^-$ and
$N_{\mathrm{pres}}(k+b)$ from above by $N_k^+$, using upper and lower
rational weights respectively on $\mathcal B(k+b)$.
Both $\widehat N(k)$ and $R_U(k)/M$ lie in $[N_k^-,N_k^+]$. Thus
\[
 2M_0\max\{\widehat N(k)-N_k^-,N_k^+-\widehat N(k)\}<\widehat N(k)
\]
certifies the rounding formula before any rank query. One can try
successive powers of two above $b$ and stop at the first successful
test or at $k_0(U)$, whichever comes first.

For example, suppose the available bounds are $M_0=2$ and $b=1$.
The dyadic test first succeeds at $m=12$, giving $k_0=4095$.
We can certify a single reading at $k=9$. The weights through $10$
are $1,e,e^2$, since $\exp(e)>10$ and $e^3>10$. Using
$2.718<e<2.719$ and $7.387<e^2<7.393$ gives $19,24,29$ presentations
through $8,9,10$, respectively, at either rounding. With these upper
weights $\widehat N(9)=24$ and $4\max\{24-19,29-24\}=20<24$.
This last test makes no claim about every $k\ge9$.

\paragraph{Recovering the presentations.}
Once a single certified reading gives \(M(c_U)\), refine all
candidate intervals simultaneously, discarding \(V\) as soon as
the intervals for \(c_V,c_U\) are disjoint. Stop when exactly
\(M(c_U)\) candidates remain. Each false candidate is eventually
excluded, so the procedure terminates and recovers every presentation.
For a finite batch of questions \(c_{U_i}=c_{V_i}\), settle the zero
cases by positivity. If any remain, put \(U=\sum_i U_i\) over those
questions. The \(i\)-th equality holds exactly when \(U-U_i+V_i\)
belongs to the recovered list.

Conversely, an equality oracle for \(\mathcal C\) selects the top rows
\(V\) with \(c_V=c_U\). A predecessor requires \(c_B<k+b\), even
for \(0\le k\le b\). Omit the identical pair \((V,B)=(U,k)\).
For every other pair Proposition~\ref{pr:germ-independence} guarantees
a first unequal Laurent coefficient. The oracle decides coefficient
equality as in Theorem~\ref{gw:singleclass}, and rational approximation
gives the sign at the first difference. Thus the intrinsic coefficient
oracle has exactly the Turing degree of equality in \(\mathcal C\).
By Theorem~\ref{th:fixed-fibre}, $R_U(k)$ is the coefficient of $\Delta$ in the Cantor normal form of $\rho(W(xa_U+k))$. Since $\Delta=\omega^\eta$, that rank is $\omega^{\eta+1}d(c_U)+\omega^\eta R_U(k)$.

For an example take \(U=N(1+Z_1)\), \(N\ge1\). Retain only presentations
supported on \(1,Z_1\) in the recovered list. Its filtered size \(J_N\)
counts nonnegative pairs \((a,b)\) satisfying \(a+b\tau=N(1+\tau)\),
where \(\tau=e^e\). Under \eqref{sch:real-input}, Corollary~\ref{cor:generators}
gives \(J_N=1\)
for every \(N\). For comparison, if
\(\tau=p/q\) in lowest terms, the solutions are \((N+ph,N-qh)\), so
\[
 J_N=1+\lfloor N/p\rfloor+\lfloor N/q\rfloor .
\]
Thus \(J_N=1\) for arbitrarily large \(N\) is equivalent to irrationality
of \(e^e\). Each individual reading determines all rational candidates
in a fixed coefficient box. Indeed it gives all integer relations
\(a+b\tau=0\) with \(\max(|a|,|b|)\le N\) by subtracting \((N,N)\)
from the retained pairs in \([0,2N]^2\).

For any fixed list of distinct atom weights \(v_1,\ldots,v_s\), the same
filter gives \(J_N\asymp N^r\), where \(r=s-\dim_{\mathbb Q}\langle v_i\rangle\).
Indeed, subtracting \(N\mathbf{1}\) gives the vectors \(z\) of the integer
relation lattice with \(z_i\ge -N\). Positivity places this set between
the lattice boxes of radii \(N\) and \(C N\) in the maximum norm, for fixed
\(C\), and the lattice has rank \(r\). For all monomials through degree
\(d\) in a finite prefix, \(s-r\) is the corresponding filtered Hilbert function.

\section{Counting distinct values at the first exponential layer}\label{sec:counts}

Alongside the presentation count \(N_{\mathrm{pres}}(t)\) of
Section~\ref{sec:mult}, consider the number of distinct values
\[
 N_{\mathrm{val}}(t)=\#\{c_A:A\in\mathcal P,\ c_A\le t\}\qquad(t\ge1).
\]
Both counts include zero. Only finitely many monomials have value at most
\(t\), and their multiplicities are bounded by \(t\). Put
\[
 s_m=\operatorname{trdeg}_{\mathbb Q}\mathbb Q(Y_0,\ldots,Y_{m-1}),
 \qquad d_m=m-s_m \quad(m\geq 1).
\]
Since \(s_{m+1}-s_m\) is either zero or one, \(d_m\) is nondecreasing.

Under \eqref{sch:real-input}, Corollary~\ref{cor:generators} gives $s_m=m$ and $d_m=0$ for every
$m$. It also gives $N_{\mathrm{pres}}(t)=N_{\mathrm{val}}(t)$ for
all $t\ge1$, since evaluation is injective.

Write $[\omega^\alpha]\xi$ for the coefficient of $\omega^\alpha$ in the
Cantor normal form of $\xi$, with value zero when that monomial is absent.
Recall $\Delta=\omega^\eta$ from Theorem~\ref{th:fixed-fibre}.

\begin{theorem}[Ranks and the counting functions]\label{th:counts}
\textup{(i)}
For every integer $n\ge1$, without assuming \eqref{sch:real-input},
\begin{equation}\label{eq:two-sequences}
       N_{\mathrm{pres}}(n)=1+[\omega^\eta]\rho(nW),\qquad
       N_{\mathrm{val}}(n)=1+[\omega^{\eta+1}]\rho(nxW).
\end{equation}
The second sequence alone has the Turing degree of equality in $\mathcal C$.

\textup{(ii)}
For natural logarithms one has, in the extended real line,
\begin{equation}\label{eq:counting-defect}
 \lim_{t\to\infty}
 \frac{\log\log N_{\mathrm{pres}}(t)-\log\log N_{\mathrm{val}}(t)}{\log\log t}
 =\sup_{m\geq1}d_m .
\end{equation}
In particular, if some \(c>0\) satisfies \(\log N_{\mathrm{val}}(t)\geq c\log N_{\mathrm{pres}}(t)\)
for arbitrarily large \(t\), then the \(Y_j\) are algebraically
independent over \(\mathbb Q\). Conversely, algebraic independence gives
\(N_{\mathrm{val}}(t)=N_{\mathrm{pres}}(t)\) for every \(t\). Formula \eqref{eq:two-sequences} expresses the limit along integer $t$ entirely in terms of ordinal coefficients.
\end{theorem}

\begin{proof}[Proof of \textup{(i)}]
For $P\ne0$ the defining formula for $\psi_P$ gives
$\psi_P<\exp(P(e))$ at every positive $x$. Indeed,
$(1+j/x)^x\le e^j$ and $(1+t/x)^x<e^t$ for $t>0$.
Consequently every bounded index of limiting value $n$, except the
constant index $n$ itself, lies strictly below $n$. An index with
limiting value smaller than $n$ also lies below it, and every larger
limiting value lies above it. Uniqueness of the presentations therefore
gives $\iota(n)=N_{\mathrm{pres}}(n)-1$. Theorem~\ref{th:fixed-fibre} proves the first
formula. Proposition~\ref{pr:bounded-linear} applied to $nx$ gives the
second. Indeed $n$ is itself a value, so $d(n)=N_{\mathrm{val}}(n)-1$ and the remaining coefficient is finite.

Given equality in $\mathcal C$, the finite candidate list below a strict
rational upper bound allows us to count the distinct values through $n$.
Conversely choose an integer $n$ strictly above both inputs and read
$d(n)$. Enumerate presentations certified by intervals to have value
below $n$, until $d(n)$ pairwise disjoint intervals have been found
around such values. These values exhaust the strict cut. By refining
intervals for each input one can exclude all but its own representative.
The same proof works with any effectively given unbounded sequence of positive
integer cutoffs.
\end{proof}

Under \eqref{sch:real-input} the counts coincide. Corollary~\ref{cor:exactreading}
therefore gives, for each $n\ge1$ and $U\ne0$,
\[
 [\omega^\eta]\rho(nW)=[\omega^{\eta+1}]\rho(nxW)=R_U(n).
\]
In this case both sides of \eqref{eq:counting-defect} vanish.
We now prove the general formula without this hypothesis.

\begin{proof}[Proof of \textup{(ii)}]
\emph{A finite set of generators.}
For fixed positive real numbers \(y_1,\ldots,y_m>1\), let \(N(u)\) count
the distinct values at \(y\) of nonnegative integer polynomials with
value at most \(e^u\). If \(s=\operatorname{trdeg}_{\mathbb Q}\mathbb Q(y)\),
then, as \(u\to\infty\),
\begin{equation}\label{eq:finite-head}
 \log N(u)\asymp_y u^{s+1}.
\end{equation}
For the lower bound choose \(s\) algebraically independent generators
from the list. In those generators take all monomials of total degree at
most \(\lfloor a u\rfloor\), where \(a>0\) is sufficiently small that
their values are at most \(e^{u/4}\). Giving each of these
\(\asymp_y u^s\) monomials a coefficient between zero and
\(\lfloor e^{u/4}\rfloor\) yields distinct values at most \(e^u\)
for large \(u\). When \(s=0\) this construction uses the constant monomial.

For the upper bound, denote the chosen transcendence basis by \(\boldsymbol{\theta}\).
Choose a vector space basis beginning with \(1\) for the finite extension
\(\mathbb Q(y)/\mathbb Q(\boldsymbol{\theta})\). In this basis multiplication by each \(y_j\)
is represented by a matrix over \(\mathbb Q(\boldsymbol{\theta})\). Fix a common nonzero
denominator \(D\in\mathbb Z[\boldsymbol{\theta}]\) for all these matrices, leaving
numerators in \(\mathbb Z[\boldsymbol{\theta}]\). Positivity bounds the total degree of
every polynomial counted by \(\lfloor u/\min_j\log y_j\rfloor=M\) and its
coefficients by \(e^u\). After multiplying the represented value by
\(D^M\), its coordinates are integer polynomials in \(\boldsymbol{\theta}\) of degree
\(O_y(u)\) and coefficient absolute sum at most \(\exp(O_y(u))\). Indeed,
each monomial contributes a product of at most \(M\) fixed numerator
matrices and compensating factors of \(D\), and there are only
\(O_y((1+M)^m)\) input monomials. Each coordinate has \(O_y(u^s)\)
possible monomial positions. Counting the integer coefficients proves the
upper bound in \eqref{eq:finite-head}. For the number of \emph{formal}
polynomials in the same \(m\) variables the corresponding logarithm is
\(\asymp_y u^{m+1}\). The same coefficient-box construction gives the
lower bound, while the degree and coefficient bounds just used give the upper.

\smallskip
\noindent\emph{Counting tail monomials.}
Fix \(m\geq1\). With \(u=\log t\) and \(\ell=\log u\), put
\[
 G_m(u)=\#\left\{(\nu_j)_{j\geq m}:\nu_j\in\mathbb N_0,\
                          \sum_{j\geq m}\nu_j e^j\leq u\right\}.
\]
We have \(\log G_m(u)=O_m(\ell^2)\): at most \(O(\ell)\) variables occur
and each exponent is at most \(u\). We also need, for \(h=u/(8\ell)\),
\begin{equation}\label{eq:tail-shell}
 G_m(u-h)\geq \tfrac12G_m(u) \qquad(u\text{ sufficiently large}).
\end{equation}
Divide the weights by \(e^m\), so that the smallest is one.
Apply Lemma~\ref{lem:boundary} to these weights. Taking
\(v=u/e^m\) and \(k=h/e^m=v/(8\ell)\), the admissible weights
are \(1,e,e^2,\ldots\), so \(A(v)\le 1+\ell\) for large \(u\).
The fraction in the boundary is at most
\(2(1+\ell)(v/(8\ell)+1)/(v-v/(8\ell))\), which tends to \(1/4\).
This proves \eqref{eq:tail-shell}.

\smallskip
\noindent\emph{Combining the estimates.}
Group a polynomial by its monomials in \(Z_m,Z_{m+1},\ldots\).
There are at most \(G_m(u)\) possible tail monomials, and each
coefficient is a polynomial in the first \(m\) variables of value
at most \(e^u\). Applying \eqref{eq:finite-head} separately to the
formal and evaluated coefficients gives
\[
 \log N_{\mathrm{pres}}(t)\ll_m G_m(u)u^{m+1},\qquad
 \log N_{\mathrm{val}}(t)\ll_m G_m(u)u^{s_m+1}.
\]
For a lower bound use all \(G_m(u-h)\) tails of weight at most \(u-h\).
Choose each head coefficient independently with value at most \(e^{h/2}\).
Every resulting polynomial has value at most
\(G_m(u)e^{u-h/2}\leq t\) for large \(u\), since \(\ell^2=o(h)\).
Distinct formal choices give distinct polynomials. By \eqref{eq:tail-shell}
and the formal coefficient estimate,
\[
 \log N_{\mathrm{pres}}(t)\gg_m G_m(u)h^{m+1}.
\]
Dividing the upper bound for the value count by the lower bound for
the presentation count gives, for each fixed \(m\),
\begin{equation}\label{eq:prefix-defect}
 \frac{\log N_{\mathrm{val}}(t)}{\log N_{\mathrm{pres}}(t)}
 \ll_m \frac{(\log\log t)^{m+1}}{(\log t)^{d_m}} .
\end{equation}
Thus a single prefix with \(d_m>0\) already gives a rate of decay for
this ratio. Taking logarithms gives
\(\log\log N_{\mathrm{pres}}(t)-\log\log N_{\mathrm{val}}(t)\geq d_m\ell-O_m(\log \ell)\)
for every fixed \(m\). This proves \eqref{eq:counting-defect} when
the \(d_m\) are unbounded.

Otherwise choose \(m\) after which \(d_m\) is constant. Every finite
tuple of subsequent generators is algebraically independent over
\(\mathbb Q(Y_0,\ldots,Y_{m-1})\), since adjoining the tuple increases
transcendence degree by its length. Distinct choices of \emph{evaluated}
head coefficients in the lower-bound construction therefore give distinct
values. Hence \(\log N_{\mathrm{val}}(t)\gg_m G_m(u)h^{s_m+1}\). Together with the upper
bound for \(N_{\mathrm{pres}}\), this gives
\(\log\log N_{\mathrm{pres}}(t)-\log\log N_{\mathrm{val}}(t)\leq d_m\ell+O_m(\log \ell)\), because
\(\log h=\ell-\log(8\ell)\). Dividing by \(\ell\) proves \eqref{eq:counting-defect}. The stated
comparison along a sequence forces this limit to be zero, hence
$d_m=0$ for every $m$. The converse follows by injectivity of
evaluation.
\end{proof}

\section{Rank announcements and the extended assignment}
\label{sec:rankannouncement}

We separate three questions. What is the rank of a specified tower?
Can we compute the rank of every term in the corresponding segment?
Which individual ranks can we calculate beyond the segment covered
by a uniform procedure? The tower manuscripts \cite{AWpartI,AWlong}
address the first question. The rank companion \cite{companion}
addresses the other two. The announcements refer to the dated
versions of these three unpublished manuscripts identified in the
bibliography. We cite them by section and result number. The
private referee package contains all three texts and their sources.
Appendix~\ref{app:extension} proves the extension from $B$ using the
inputs specified there. Independence from \eqref{sch:real-input}
throughout this section concerns the transcendence hypothesis alone.

\paragraph{From upper bounds to exact values.}
For $d\ge2$ the following table compares the September bounds
\cite[Theorem~24.1 and Proposition~25.1, pp.~36--37]{AWbounds}
with the exact ranks announced in
\cite[Theorem~21]{AWpartI} and
\cite[Theorem~56]{AWlong}. Both columns concern $\rho(E_n(x^d))$. The row $n=3$ uses the
separate Proposition~25.1 of \cite{AWbounds}, which improves the
general index $2+3(3+3)/2=11$ to $10$. None of the formulas
requires the real Schanuel inequality.
\begin{center}
\renewcommand{\arraystretch}{1.28}
\begin{tabular*}{.89\linewidth}{@{\extracolsep{\fill}}lll@{}}
\toprule
Height & Strict upper bound in \cite{AWbounds} & Exact rank in \cite{AWpartI,AWlong}\\
\midrule
$n=2$ & $\omega_7(1)$ & $\omega_3(2d)$\\
$n=3$ & $\omega_{10}(1)$ & $\omega_4(2d)$\\
$n\ge4$ & $\omega_{2+n(n+3)/2}(1)$ & $\omega_{n+1}(2d)$\\
\bottomrule
\end{tabular*}
\end{center}
At heights zero and one, for all $d\ge1$,
\[
   \rho(x^d)=\omega^d,\qquad
   \rho(2^{x^d})=\omega_2(2d-1).
\]
The second formula is Dahn's \cite{Dahn}. For the linear input
the answer is $\rho(E_n(x))=\omega_{n+1}(1)$ for every $n\ge1$.
At $n=2$ this is the result of van den Dries and Levitz \cite{DL}.
For $n\ge2$ the powers $x^m$ are cofinal among the Skolem
functions below $2^x$, and the tower calculation gives
\[
  \rho(E_n(x))=\sup_{m\ge2}\rho(E_{n-1}(x^m))
              =\omega_{n+1}(1)
\]
by \cite[proof of Theorem~12]{AWpartI}. Thus for
$N=f(2)\ge3$ the comparison $f<E_{N-2}(x)$ used in
Proposition~\ref{pr:at-two} now yields $\rho(f)<\omega_{N-1}(1)$.

Two further endpoint values, also independent of any transcendence hypothesis, are
\[
 \rho\bigl(2^{x2^x+x^d}\bigr)
   =\omega^{\omega^{\omega\cdot2}+\omega^\omega+\omega^{2d-1}}
       \quad(d\ge2),\qquad
 \rho(2^{3^x})=\omega_2(\omega^2+\omega).
\]
See \cite[Corollary~44.13]{companion} for the first and
\cite[Theorem~42, with $d=3$]{AWlong} for the second.
Appendix~\ref{app:towers} gives the dependence on the rate and height.

\paragraph{Individual ranks and the arithmetic input.}
Below $2^{x^d}$ the rank map has the Turing degree of equality of two
positive exponential constants of depth at most $d-1$, uniformly
in $d\ge1$. Below $2^{2^x}$ it has the degree of the full test
$Z_+$ \cite[Corollaries~40.7--40.8]{companion}. The ranks on the
open interval $J_*<f<2^xJ_*$ with $J_*=2^{x2^x+x^2}x^x$
already suffice to recover $Z_+$
\cite[\S42.6]{companion}. The upper reduction for that
interval is \cite[Theorem~42.9]{companion}.
We describe how far the reduction of individual ranks to $Z_+$ now extends.

\paragraph{The uniform assignment and its inverse.}
For this calculation put
\[
 E=2^x,\quad H=2^E,\quad L=H^x=E^E,\quad L_d=L2^{x^d},
 \qquad \Lambda=\rho(H),\quad \Xi=\rho(L).
\]
Here and in Appendix~\ref{app:extension}, $E=E_1(x)$ and $H=E_2(x)$.
We write $\Xi$ for the companion's ordinal $W$ and $L_d$ for its
function $Z_d$, reserving $W=x^{x^2+x}$ and the indeterminates $Z_j$
for the calculation at $W$. The symbols $B,D,K,J,F$
will denote fixed endpoints from now on.
Write $C(g)=\{f\in\mathrm{Sk}:f<g\}$ and $C_0(g)=C(g)\cup\{0\}$.
We shall use the functions
\[
 \begin{gathered}
 B=LH=2^{(x+1)2^x},\qquad D=(2E+1)^E=(2^{x+1}+1)^{2^x},\\
 K=EB,\qquad J=H(2H+1)^x,\qquad F=K+Lx^x .
 \end{gathered}
\]
They satisfy $B<D<K<J<F<L3^E<2^{3^x}$.
The endpoint calculations give $\Lambda=\omega^{\omega^\omega}$,
$\Xi=\omega^{\omega^{\omega\cdot2}}$ and
\[
 \rho(L_4)=(\Xi\Lambda)\omega^{\omega^7}
          =\omega^{\omega^{\omega\cdot2}+\omega^\omega+\omega^7}.
\]
Put $\Theta=\Xi\Lambda^2$. These endpoint calculations use no
transcendence hypothesis.

In a \emph{hereditary Cantor normal form}, each exponent in
the finite Cantor normal form is itself written in this way,
recursively down to zero. The \emph{canonical term} is the first
representative of a function in the enumeration by number of nodes
and then by prefix code, for a fixed order on the symbols.
A rank query takes a term in the indicated segment and returns
the hereditary form of its rank. The inverse takes such a form
through the endpoint rank and returns the canonical term.

\begin{theorem}[Individual ranks through the first half-integer coefficients]\label{th:exact-oracle}
\textup{(i) Earlier assignment \cite[Theorem~44.19]{companion}.}
On $0<f\le B$, the rank map, its inverse and $Z_+$ are pairwise
Turing equivalent. Membership is decidable without an oracle.
The same assertions hold uniformly through each $L_d$, $d\ge3$.
One has $\rho(B)=\Theta$.

\textup{(ii) Extension using the companion inputs listed in Appendix~\ref{app:extension}.}
The same equivalences and membership assertion hold on $0<f\le D$
and $0<f\le F$. The ranks are
\[
 \begin{aligned}
 \rho(D)&=\Theta\cdot2,\qquad
 \rho(K)=\Theta\,\omega^{\omega\cdot2},\\
 \rho(J)&=\rho(K)+(\Xi\Lambda)\,\omega^{\omega+1},\\
 \rho(F)&=\rho(K)+(\Xi\Lambda)\,\omega^{\omega^2}.
 \end{aligned}
\]
\textup{(iii) Restricted queries.}
Already the ranks on $L_3<f<L_4$ compute $Z_+$.
\end{theorem}

Part~(i) is an input. We prove part~(iii) and the lower reductions
below. Appendix~\ref{app:extension} proves part~(ii) from the earlier
results listed there, giving the argument also recorded in
\cite[Theorems~44.22 and~44.23]{companion}.
Neither of those theorems is a premise of the proof.
None of the reductions or endpoint calculations assumes
\eqref{sch:real-input}.

\paragraph{The finite-degree calculation.}
A term in
$C(L_d)$ admits a presentation
\[
 f=\sum_j h_j(E+R_j)^E+\sum_i u_i(Q_iH+r_i)^x+t,
\]
where $h_j,u_iQ_i^x\in C(2^{x^d})$, $u_i,Q_i$ are positive
Skolem terms, $\deg R_j<d$ with $R_j\in\mathbb N_0[x]$,
$r_i\in C_0(H)$ and $t\in C_0(L)$. Zero polynomials and empty
sums are allowed. For $C(B)$ allow arbitrary $R_j$ and
$h_j,u_iQ_i^x\in C(H)$. We use the grade bound of
Section~\ref{sec:rankbound}. After removing factors equal to one and simplifying powers with
base or exponent one, positivity bounds the number of summands
and the grades of all constituents by $f(2)$. The same
bound applies to a representation of $t$ as a sum of $P(x)^E h_P$
with $0\ne P\in\mathbb N_0[x]$ and $h_P\in C(H)$. Finite enumeration
and identity tests thus suffice for membership. Taking a common
degree bound gives
\[
 C(B)=\bigcup_{d\ge3} C(L_d).
\]

The summand $t$ is the \emph{tail}, and the term left after
setting $t=0$ is its \emph{centre}. The \emph{normalized head}
is obtained by setting $r_i=t=0$ and dividing by $L$.
A \emph{reading} is the value of the coefficient or moment currently
being compared. Distinct presentations can give the same reading.

There are two comparison steps in the upper reduction.
For the first, compare the heads. Put $V_R=(1+R/E)^E$. After grouping by $R$, the
head has the form $G=\sum_R h_R V_R$, with the $u_iQ_i^x$ included
in $h_0$. The coefficients are unique, and replacing every $V_R$
by $e^R$ preserves the order of whole heads
\cite[Proposition~44.15a]{companion}.
After splitting each multiplier into terms $x^tQ^x$ as in
\cite[Proposition~44.15]{companion}, the leading factor at the
highest scale of each resulting summand is $(c x^k)^{x^{d-1}}$, where
$k\ge0$ and $c=b e^s$ for integers $b\ge1,s\ge0$. Fix this
pair $(k,c)$ and divide out the factor. The remaining comparisons
use a degree and a rate at each scale $d-2,\ldots,1$, then an
ordinary degree. These give $2d-3$ coordinates, five for $d=4$.
Keep all realizations of tied readings.
At the earlier coordinates the factor
$\Phi_R=e^{-R}(1+R/E)^E$ remains whole. Multiplication by $L$ replaces
it by $e^{-R}(E+R)^E$. The finite zero bound in
\cite[\S22]{companion} reduces identity of each such projected
difference to finitely many integer samples, at which $Z_+$
suffices. For unequal projections the first nonzero coefficient
determines the sign. At the final rate the expansion of $\Phi_R$
contributes polynomial coefficients at rates $2^{-m}$, with
only finitely many $m$ above each positive cutoff.

For the second comparison, fix a head and compare its centres.
The presentations of the fixed head before perturbation
are finite up to germ equality by the grade bound applied after
multiplication by $L$. Clear the denominators of the moments
using the product $D_0$ of the distinct $Q_i$ across that list. The $j$th cleared moment is
\[
              \sum_i u_iQ_i^x(D_0/Q_i)^j r_i^j\in C_0(H).
\]
The first unequal moment orders the centres with their old tails.
With $m$ distinct nonzero arguments $r_i/Q_i$ across both
choices, the first $m$ moments suffice by the Vandermonde
determinant. This bound is sharp for initial moments. For every $m\ge2$ the two parity sums of
$\binom mi(H+i)^x$, $0\le i\le m$, with $i=0$ treated as a fixed
term, agree through moment $m-1$ and differ by $m!$ in absolute
value at moment $m$ \cite[Proposition~44.19a]{companion}.
For $f<B$, Theorem~44.19 of \cite{companion} locates the first moment among
the values attained by the allowed presentations, then counts the
distinct centres at each tie and adds the contribution of the tail. The lower ranks use only
$Z_+$ by \cite[Corollary~40.7 and Theorem~41.2]{companion}.

\paragraph{The interval from $B$ to $D$.}
Taking the upper head $A=1$ in Appendix~\ref{app:ext-upper} gives
\[
 B\le f<D \quad\Longleftrightarrow\quad
 f=H(H+r)^x+g,\qquad r\in C_0(H),\quad g\in C_0(B).
\]
The case $f=D$ is tested separately. The expansion of $H(H+r)^x$
begins with $B+xrL$. If $G$ is the normalized head of $g$, the
first comparison after $B$ must therefore use $G+xr$. For $g=0$
take $G=0$. Every old head occurs by choosing $r=0$, and $xr$
can always be absorbed into the coefficient of $V_0$.

At combined head $x$ we obtain the following order of the first three
centres (compare \cite[proof of Theorem~44.22]{companion}).
\[
             B+xL < H(H+1)^x < B+x(H+1)^x .
\]
Indeed $G+xr=x$ leaves either $r=1,G=0$ or $r=0,G=x$.
The first choice gives $H(H+1)^x$. In the second, a nonconstant
label $R$ would give $V_R\ge V_x\sim e^x$, and $Q_i\ne1$ would
give $Q_i^x\ge2^x$ eventually. Thus only constant labels and
$Q_i=1$ can occur. The constant labels give bounded factors
$V_R\ge1$. Some multiplier must be nonconstant, hence at least
$x$ eventually. It must therefore be $x$ itself, with label zero
and no other positive summand. In particular $x$ cannot split
as $(x-1)+1$ in $\mathbb N_0[x]$.

Thus the centres in the second case are precisely
$B+x(H+s)^x$ with $s\in C_0(H)$, starting at $s=0,1$.
Their coefficients of $L/H$ are $x^2s$, whereas
\[
 H(H+1)^x=B+xL+\binom{x}{2}L/H+O(x^3L/H^2).
\]
Since $0<\binom{x}{2}<x^2$ eventually and $1$ is the least
positive $s$, no centre intervenes. Each admits every tail below
$L$, and all these tails are $o(L/H)$ by Appendix~\ref{app:ext-sep}.

More generally, let $S_j=\sum_i u_iQ_i^x(r_i/Q_i)^j$ be the
moments in a presentation of $g$. At a fixed combined head the
successive coefficients of $L/H^j$ for $j\ge1$ are
\[
 \frac{\binom{x}{j}}{j+1}
       \bigl((j+1)S_j+(x-j)r^{j+1}\bigr).
\]
Appendix~\ref{app:ext-ties} locates the first such coefficient among
all presentations of the combined head and resolves ties by a finite
recurrence. Write the combined head as $\sum_R h_R V_R$.
For $h_0=0$ there is a single centre. For $h_0>0$ the centres
contain a copy of $C_0(H)$, and their first coefficients, after
a common scaling and translation, lie in $C_0(H)$ with finite
fibres. Thus the centres have type $\Lambda$ in this case, since
$\omega\Lambda=\Lambda$. Each centre admits a tail of type $\Xi$.
Each head therefore contributes the same order type as in $C_0(B)$.
Summation gives $\ot([B,D))=\rho(B)$ and hence
$\rho(D)=\rho(B)\cdot2$.

\paragraph{Why the calculation changes at $K$.}
Below $K$, several terms $uH(H+r)^x$ can contribute to the first
variation. It can still be absorbed into the coefficient of $V_0$.
On $[K,F)$ the upper term has the form $H(2H+r)^x$, and
\[
             H(2H+r)^x=K+\tfrac12 xErL+o(L).
\]
Already at $J$ the correction $xE/2$ lies outside the previous
set of heads (Appendix~\ref{app:ext-digits}). Doubling the
combined head restores integer coefficients. One must then
determine exactly which coefficients can be odd.
Formula~\eqref{half:digits} gives the answer. The individual
rank formulas are \eqref{half:below-K} for $B\le f<K$
and \eqref{half:above-K} for $K\le f<F$. The examples in
Appendix~\ref{app:ext-examples} illustrate both a tie between
distinct centres and two presentations of the same centre.

\begin{proof}[Proof of Theorem~\ref{th:exact-oracle}\textup{(iii)} and the lower reductions]
Let $f_1,f_2$ be the two query terms of Theorem~\ref{thm:leading},
in the order given there. The input constants are equal precisely
when $\rho(f_1)<\rho(f_2)$. Since $f_1,f_2<H<L_3$, these queries
work on every closed segment in Theorem~\ref{th:exact-oracle},
including the one through $L_3$. For the open interval use
$L_3+f_1,L_3+f_2$. Both lie strictly between $L_3$ and $L_4$,
and addition of $L_3$ preserves their eventual order. The same
translation with $J_*$ in place of $L_3$ explains the lower
reduction on $(J_*,2^xJ_*)$ above, since $0<f_i<H<J_*$.
Only the order of the translated pair is needed.

The equivalence of the two maps on a closed segment is an
elementary search. With the rank oracle, enumerate terms in canonical
order, discard nonmembers by the membership test and stop at the
first occurrence of the desired rank. With the inverse oracle,
enumerate finite hereditary Cantor forms through the endpoint in
code order and test the returned representatives for identity with
the input. Every ordinal up to the endpoint rank occurs, and
distinct functions have distinct ranks.
\end{proof}

The reductions in Theorem~\ref{th:exact-oracle} use no
transcendence hypothesis. Under \eqref{sch:real-input} we may answer each
$Z_+$ query by Theorem~\ref{th:specialize}, obtaining ordinary
algorithms for both maps. The content of the relative statement
lies chiefly in the upper reduction. Part~(i) supplies it through
$B$. To continue beyond $B$ we must locate a given head, count the
centres preceding the given one and then locate the tail.

\paragraph{Unconditional ranks for polynomial perturbations.}
For every $R\in\mathbb N_0[x]$ the companion gives an ordinary
algorithm for the rank of $F_R=(E+R)^E$. Suppose first that
$R=\sum_{q=0}^{m}r_qx^q$ with $m\ge1$ and $r_m>0$. Put
\[
 \beta_j=\omega^{\omega^{2j-3}}\quad(j\ge2),\qquad
 \nu(s)=\sum_{i=1}^{s}\lfloor e^i\rfloor,\qquad
 a(s)=\#\{P\in\mathbb N_0[z]:P(e)<e^s\}.
\]
Both the ordinal product and the sum in the exponent below are
taken in descending order $q=m,m-1,\ldots,1$. In the notation of
\cite[Proposition~44.19b, (75)]{companion}, with
$\Xi$ in place of the companion's $W$, one has
\[
 \begin{aligned}
 \rho(F_R)&=(\Xi\Lambda)
       \left(\prod_{1\le q\le m}^{\downarrow}
               \beta_{q+1}^{\nu(r_q)}\right)a(r_0)\\
 &=\omega^{\,\omega^{\omega\cdot2}+\omega^\omega+
           \sum_{q=m,\ldots,1}\omega^{2q-1}\nu(r_q)}\cdot a(r_0).
 \end{aligned}
\]
Indeed the order-preserving replacement of $V_R$ by $e^R$ allows
a descent on the degree. At scale $q$ the pairs preceding
$(0,e^{r_q})$ are $(0,b e^s)$ with $b\ge1$, $s\ge0$ integers
and $b e^s<e^{r_q}$. There are $\nu(r_q)$ of them, each with
coefficient order type $\beta_{q+1}$. At equality $b=1$ and
$s=r_q$ are forced. Removing the factor $e^{r_qx^q}$ leaves
exactly the coefficient problem one degree lower. At the bottom
only the $a(r_0)$ constant readings precede $e^{r_0}$. These
finite counts are effective by transcendence of $e$ and rational
approximation. The leading nontrivial factor makes the head
position a limit, so the complete rows contribute the left
factor $\Xi\Lambda$.

For a constant $R=c$, sum instead over $P\in\mathbb N_0[z]$ with
$P(e)<e^c$ in increasing order of $P(e)$, including $P=0$.
The summand is $\Xi\Lambda$ if $P(0)>0$ and $\Xi$ otherwise.
This gives $\rho(L)=\Xi$ and $\rho((E+1)^E)=(\Xi\Lambda)\cdot2$.

For positive degree, $L_m<F_R<L_{m+1}$ since
$\log(F_R/L)=R+o(1)$. For instance $\nu(1)=2$, $a(1)=3$ and
$a(0)=1$ give
\[
 \begin{aligned}
 \rho\big((2^x+x^3+x^2+x+1)^{2^x}\big)
     &=(\Xi\Lambda)\,\beta_4^2\beta_3^2\beta_2^2\cdot3,\\
 \rho\big((2^x+x^4)^{2^x}\big)
     &=(\Xi\Lambda)\omega^{\omega^7\cdot2}.
 \end{aligned}
\]
The second term lies strictly between $L_4$ and $L_5$. As $m$
increases, the terms $(2^x+x^m)^{2^x}$ are cofinal below $B$.

\paragraph{Dependence on the lower ranks.}
For nonconstant $R$ the head $V_R$ has just one centre and the
next head is $V_R+1$ \cite[proof of Proposition~44.19b]{companion}.
Its centres are $F_R+(H+r)^x$ in increasing
order of $r\in C_0(H)$. Each carries an entire tail of type $\Xi$.
Writing $\rho_0(0)=0$ and $\rho_0(f)=1+\rho(f)$ for $f>0$ gives,
for $t\in C_0(L)$,
\[
 \rho\big(F_R+(H+r)^x+t\big)
        =\rho(F_R)+\Xi+\Xi\rho_0(r)+\rho_0(t).
\]
Thus adding $(H+1)^x$ adds $\Xi\cdot2$ on the right. The identity
holds without the external transcendence input. Computing its
value for arbitrary $r,t$ has the degree of $Z_+$. The upper
bound follows from Theorem~\ref{th:exact-oracle}. Conversely,
fix $R$ and set $r=0$. Effective ordinal left subtraction of
$\rho(F_R)+\Xi$ recovers $\rho_0(t)$ for all $t<L$. Already
the subcut $0<t<H$ suffices to recover $Z_+$.

\paragraph{Numerical coefficients.}
For positive degree $j$, the companion's effective rank intervals determine
the two highest coefficients. At odd degree $j=2d-1$, the ordered pair
$(A,k)$ in \cite[Corollary~17.11]{companion} gives
$(c_j,c_{j-1})=(A-1,k)$. At even degree $j=2d-2\ge2$, the pair $(k,a)$
in \cite[Lemma~17.2 and Theorem~17.4]{companion} gives
$(c_j,c_{j-1})=(k,a-1)$. In each case the next endpoint increases the
second coefficient by one. At degree zero the single coefficient is the
degree of the ordinary polynomial $f$. For any computable nondecreasing
unbounded width $w$, Theorem~\ref{thm:leading} proves that the numerical
coefficient oracle computes $Z_+$. The converse follows from the companion's
full-rank algorithm \cite[Corollary~40.7]{companion} by extracting the
specified positions from the computed rank.

\paragraph{The full rank map.}
Using the same external upper bound $\ot(\mathrm{Sk})\le\varepsilon_0$
from \cite[Corollary~26.2]{AWbounds} as in the introduction,
the companion gives one algorithm
with oracle $0^{(\varepsilon_0)}$ for the hereditary Cantor normal form
of every individual rank \cite[Theorem~43.10]{companion}.
Here $J_0=\varnothing$, $J_{\xi+1}=J_\xi'$,
$J_\lambda=\bigoplus_n J_{\lambda[n]}$ at limits below $\varepsilon_0$,
and $0^{(\varepsilon_0)}=\bigoplus_{n\ge1}J_{\omega_n(1)}$.
For a nonzero limit $\lambda<\varepsilon_0$, separate one copy of its last
Cantor monomial, writing $\lambda=\alpha+\omega^\beta$. Take
$\lambda[n]=\alpha+\omega^\gamma(n+1)$ if $\beta=\gamma+1$, and
$\lambda[n]=\alpha+\omega^{\beta[n]}$ if $\beta$ is a limit, with $n\ge0$.

\paragraph{What remains open beyond $F$.}
The proof on $[K,F)$ uses exponential-polynomial expansions of
coefficients below $x^x$. Its endpoint $F$ is not maximal.
Integrality gives $\rho(F+1)=\rho(F)+1$. More generally, under
$\ot(\mathrm{Sk})\le\varepsilon_0$, the first omitted germ in any
proper initial segment has a finite hereditary rank notation.
Given this notation and a term for the germ, identity testing adds
that case. This gives no uniform way to obtain the notation.

Appendix~\ref{app:beyond} gives individual ranks above $F$.
It remains open whether $Z_+$ suffices uniformly for all
$f<2^{3^x}$. Even when comparison is available, one must compute
the order type of the attainable coefficients preceding a given one
and count the distinct continuations of tied presentations
\cite[Appendix~A]{companion}.

\appendix
\section{Further announcements on individual ranks}\label{app:exact-ranks}

We announce further results from the long tower manuscript
\cite{AWlong} and the rank companion \cite{companion}. The references
below give the proofs. These formulas for particular functions require
no hypothesis on exponential constants. We use ordinary ordinal
arithmetic throughout.

\subsection{Towers over exponential inputs}\label{app:towers}

Recall $E_0(u)=u$, $E_{n+1}(u)=2^{E_n(u)}$, $\omega_0(a)=a$ and
$\omega_{n+1}(a)=\omega^{\omega_n(a)}$. Put
$b_d=\omega^2(d-2)+\omega$ for integers $d\ge2$.
The table gives the ranks at every positive height. In the last
two rows take $d\ge3$.
\begin{center}
\renewcommand{\arraystretch}{1.25}
\begin{tabular*}{.90\linewidth}{@{\extracolsep{\fill}}lll@{}}
\toprule
Input $u$ & $\rho(2^u)$ & $\rho(E_n(u))$ for $n\ge2$\\
\midrule
$x^x$ & $\omega_3(3)$ & $\omega_{n+2}(3)$\\
$d^x$ & $\omega_2(b_d)$ & $\omega_{n+1}(b_{d+1})$\\
$xd^x$ & $\omega_2(b_d+\omega)$ & $\omega_{n+1}(b_{d+1}+\omega)$\\
\bottomrule
\end{tabular*}
\end{center}
The first row is \cite[Theorem~51]{AWlong}. The last two
follow from \cite[Theorems~42 and~69, Corollary~94 and Theorem~95]{AWlong}.

To see the change of parameter, put $r=d-1\ge2$. For $n=1,2$ the
cut at $E_n(d^x)$ is the increasing union of those at $E_n(x^k r^x)$,
$k\ge2$. At height one the ranks of the latter cuts are
$\omega_2(\omega^2(r-1)+2k-3)$, with supremum $\omega_2(b_d)$.
At height two the estimates are
\[
 \omega_3(\omega^2r+2k-3)\ \le\ \rho(E_2(x^k r^x))\
                  \le\ \omega_3(\omega^2r+8k+9).
\]
Both bounds have supremum $\omega_3(b_{d+1})$. These estimates
include $r=2$ \cite[Theorems~36, 61, 69 and~93, proof of
Corollary~94]{AWlong}. For instance,
\[
 \rho(2^{3^x})=\omega_2(\omega^2+\omega),\qquad
 \rho(2^{2^{3^x}})=\omega_3(\omega^2\cdot2+\omega).
\]
For $d=2$ the corresponding inner inputs are simply $x^k$,
so the polynomial tower calculation applies. Indeed $E_n(2^x)=E_{n+1}(x)$,
so $\rho(E_n(2^x))=\omega_{n+2}(1)$ for $n\ge1$.

\paragraph{Shifts inside the tower.}
For integers $c\ge0$ and $a\ge1$ one has
\[
\begin{aligned}
 \rho(E_2(x^2+c))&=\bigl(\omega_3(4)\bigr)^{1+\omega^\omega\cdot(2^{2^c}-2)},\\
 \rho(E_2(x^x+ax))&=\bigl(\omega_4(3)\bigr)^{\omega_2(b_{2^a})}.
\end{aligned}
\]
In the first exponent the initial $1$ counts the empty product.
Each integer $2\le M<2^{2^c}$ contributes $\omega^\omega$
positions. For $c>0$ the first such block absorbs the initial $1$
in ordinal addition. For $c=0$ only the empty product remains,
giving $\rho(E_2(x^2))=\omega_3(4)$. See \cite[Fact~C.F and
Theorems~106 and~118]{AWlong}.

At height one, take either $u=p^x$ with $p$ prime and $k$ any
positive integer, or $u=x^x$ with $k\in\{1,2\}$. For a Skolem
function $h<u$ or $h=0$, \cite[Proposition~107]{AWlong} gives
\[
 \rho(2^{ku+h})=\rho(2^u)^{\,2^k-1}\bigl(1+\rho(2^h)\bigr).
\]
Thus $\rho(2^{x^x+2^x})=\omega_3(3)\,\omega_3(1)$.

\paragraph{A composite rate.}
Write $r_d=\rho(2^{d^x})=\omega_2(b_d)$ for $d\ge2$.
For every integer $m\ge1$,
\[
       \rho(2^{6^x+x^m})=r_6\,r_3\,r_2\,\omega_2(2m-1).
\]
Indeed $x^m=o(2^x)$ and $\rho(2^{x^m})$ is a limit. The two
middle factors arise from the proper divisors $3$ and $2$ of $6$,
in that order \cite[Theorem~121]{AWlong}.

\paragraph{Higher powers of $x$ in the input.}
For $d\ge3$ and $\ell\ge2$ integral,
$\rho(2^{x^\ell d^x})=\omega_2(\omega^2(d-1)+(2\ell-3))$.
Put $\theta=\omega^2d+(2\ell-3)$. At height two the quotient
of the strict cut by bounded ratio has type $\omega_2(\theta)$.
For every $n\ge2$ the full rank satisfies
\[
 \omega_{n+1}(\theta)\le \rho(E_n(x^\ell d^x))\le\omega_{n+1}(\theta+1).
\]
The full value remains open even for $E_2(x^2 3^x)$
\cite[Theorems~69 and~96 and \emph{Open questions for unrestricted mixed inputs}]{AWlong}.

\subsection{Finite counts in individual ranks}\label{app:counts}

\paragraph{The first four multiples of $T$.}
As in Section~\ref{sec:projection}, put
\[
 W=x^{x^2+x},\qquad T=(x\,x^x+(x+1)^x)^x,\qquad
 \Delta=\rho(W)=\omega^{\omega^4+\omega^2\cdot2}.
\]
The ratio $T/W$ tends to $\tau=e^e$. The calculation of $\rho(T)$
extends to the next three multiples \cite[Corollary~18.16]{companion}.
Writing $\rho(NT)=\Delta\cdot c_N$, one obtains
\begin{center}
\renewcommand{\arraystretch}{1.15}
\begin{tabular*}{.63\linewidth}{@{\extracolsep{\fill}}lrrrr@{}}
\toprule
$N$&1&2&3&4\\
\midrule
$c_N$&71&479&1831&5314\\
\bottomrule
\end{tabular*}
\end{center}
For $1\le N\le4$ the coefficient $c_N$ counts the tuples
$(a_0,\ldots,a_4,b,c)\in\mathbb N_0^7$ satisfying
\[
        \sum_{j=0}^4 a_j e^j+(b+ce)\tau<N\tau .
\]
This includes zero. Since $4<\log(4\tau)<5<e^2$, the only
$P\in\mathbb N_0[z]$ with $\exp(P(e))<4\tau$ are
$0,1,2,3,4,z,z+1$. For $Q_{50}(y)=\sum_{j=0}^{50}y^j/j!$ use
\[
 Q_{50}(y)<\exp(y)<Q_{50}(y)+
        \frac{y^{51}}{51!(1-y/52)}\qquad(0<y<52)
\]
first at $1$ and then at the bounds for $e$. Round outwards to
multiples of $10^{-14}$ for both $e$ and $\tau$. Enumerate tuples
coordinate by coordinate, stopping each loop when the lower bound
for the sum exceeds the upper bound for $4\tau$. The resulting
$5315$ intervals are pairwise disjoint. Only $b=N$ with all other
entries zero gives $N\tau$. Thus the strict counts give the ranks by
Theorem~\ref{th:fixed-fibre}.

The accompanying script \texttt{verification/check\_counts.py} uses
rational endpoints throughout. Of the $5314$ adjacent pairs in
increasing order, all but seven have interval gap at least $10^{-4}$.
For each of the seven, subtracting the earlier tuple from the later
one gives $(-18,-4,-1,-1,0,1,1)$. Thus the minimum gap is
\[
  (1+e)\tau-(18+4e+e^2+e^3)
       \ \in\ (0.000097580240,\,0.000097580242).
\]

\paragraph{Multiplication tables and polynomial values.}
Let $M_\times(A,n)=\#\{ij:1\le i\le A,\ 1\le j\le n\}$. For integers
$d,b\ge2$, $A\ge1$ and $k\ge0$, \cite[Theorem~35.1]{companion}
gives
\[
 \rho\big(A^{x^d}x^{k x^{d-1}}b^{x^{d-1}}\big)
  =\omega^{\,\omega^{2d-1}(A-1)+\omega^{2d-2}k+
                         \omega^{2d-3}M_\times(A,b-1)} .
\]
For instance, $M_\times(3,3)=6$, so
$\rho(3^{x^4}4^{x^3})=\omega^{\omega^7\cdot2+\omega^5\cdot6}$.
For shifted bases \cite[Corollary~36.7]{companion} gives
\[
 \rho((x+1)^{x^3})=\omega^{\omega^6+\omega^4+\omega^3\cdot2},\qquad
 \rho((x+2)^{x^3})=\omega^{\omega^6+\omega^4+\omega^3\cdot14}.
\]
The counts are $a(1)-1=2$ and $a(2)-1=14$ in the notation of
Section~\ref{sec:rankannouncement}, since here only positive
polynomial values in $e$ are counted. The difference from $\nu$
has a simple source. At degree $q\ge1$ in $F_R$ the numbers $be^s$
are bases raised to $x^q$, so distinct rates give separate positions.
Here the terms $(x+j)^x$ can be added \emph{before} the outer
$x^2$-power. Dividing their sum by $x^x$ gives a limiting
coefficient $P(e)$, since $(x+j)^x/x^x\to e^j$. For instance
$1+e$ contributes to $a(2)-1$ but is not a single rate $be^s$
counted by $\nu(2)=9$ \cite[Theorem~36.6 and Proposition~44.19b]{companion}.

\subsection{Individual ranks beyond the uniform assignment}\label{app:beyond}

Keep the notation $E,H,L,K,F$ of Section~\ref{sec:rankannouncement}
and put $R_p=\rho(p^{xE})$. For $j\ge1$,
\cite[Proposition~44.20 and Corollary~44.21]{companion} gives
\[
 R_{2j}=\omega_2(\omega(j+1)),\quad
 R_{2j+1}=\bigl(\omega_2(\omega(j+1))\bigr)^2,\quad
 \rho(x^{xE})=\omega_2(\omega^2).
\]
In fact, for integers $p\ge3$ and nonzero $P\in\mathbb N_0[x]$,
\[
 \rho\bigl(p^{xE}P(x)^E\bigr)
     =R_p\cdot\bigl(\omega_2(\omega\lceil p/2\rceil)\bigr)^{\iota_{\rm pol}(P)},
\]
where $\iota_{\rm pol}(m)=m-1$ for constants and $\iota_{\rm pol}(P)=P(\omega)$ in
descending degree for nonconstant $P$. In particular $R_2=\Xi$ and $R_3=\Xi^2$.
Since $F/K\to1$ and $\log_2 K=(x+1)E+x$, while
$x\log_2 x=o((3/2)^x)$, we have
$F<3^{xE}<x^{xE}<2^{3^x}$ eventually. A uniform computation
throughout these intervals relative to $Z_+$ remains open.

\section{Individual Skolem ranks beyond the first overlap}
\label{app:extension}

We prove Theorem~\ref{th:exact-oracle}(ii) from the companion
results specified below. Recall
\[
 \begin{gathered}
 E=2^x,\quad H=2^E,\quad L=H^x,\quad B=LH,\quad D=(2E+1)^E,\\
 K=EB,\qquad J=H(2H+1)^x,\qquad F=K+Lx^x .
 \end{gathered}
\]
Since $D/B\to\sqrt e$, $K/B=E$, $(J-K)/L\sim xE/2$ and
$L3^E/B=(3/2)^E$, we have $B<D<K<J<F<L3^E$.
Write $\Lambda=\rho(H)$, $\Xi=\rho(L)$ and $\Theta=\rho(B)=\Xi\Lambda^2$.
Adjoining zero to the strict cut $C(g)$ gives $C_0(g)$, with
$\rho_0(0)=0$ and $\rho_0(f)=1+\rho(f)$ for $f>0$.
We use ordinary ordinal operations. Here $T$ denotes a combined head.

\paragraph{Inputs from the rank companion.}
References to Sections~22, 40, 41 and 44 are to the dated manuscript
\cite{companion}. We use its germ identity test (\S22), the lower
ranks (Corollary~40.7 and Theorem~41.2), the expansion below $x^x$
(proof of Lemma~41.1), and the assignment through $B$ (Theorem~44.19).
Proposition~44.15a, Lemma~44.16 and Corollary~44.17 give the order,
separation and weights of the lower heads. Lemma~44.18 computes
positions in finite unions of first moments. We check its hypotheses in
Appendix~\ref{app:ext-ties}. Proposition~41.5 is used only for
comparison after the calculation. We use no assignment above $B$.

\subsection{The two rates and the upper heads}\label{app:ext-upper}
Put $V_s=(1+s/E)^E$. We derive the presentation directly at
the rate $3$. The positive functions below $L3^E$ are the nonzero sums
\begin{equation}\label{half:top}
 f=g+\sum_R h_R(2E+R)^E+\sum_\ell u_\ell H(q_\ell H+r_\ell)^x .
\end{equation}
Here $g\in C_0(B)$, $R\in\mathbb N_0[x]$, the occupied $h_R,u_\ell,q_\ell$
are in $C(H)$, and $r_\ell\in C_0(H)$. All sums are finite and
either displayed sum may be empty.

\paragraph{A direct proof at $P=3$.}
After removing unit bases, each exponent $v$ is less than
$(x+\log_2 3)E<3^x$ eventually. By the proof of Lemma~41.1,
$v=pE+xS+k$ for $p,S\in\mathbb N_0[x]$ and $k\in\mathbb N_0$. Write
$b^v=(b^p)^E(b^S)^x b^k$, omitting zero exponents. Distribute
outer products over sums and expand constant powers, recursively
processing the exposed copies of $b$. Stop at each outer $x$-power
or $E$-power. This recursion terminates by descent on the original
subterm. By Theorem~41.2, terms below $L$ are finite sums of
$Q(x)^E h$ with $Q$ polynomial and $h<H$. They are closed under
addition and multiplication since each positive $h<H$ has logarithm
bounded by a polynomial. Thus a product reaching $L$ has exactly
one factor reaching $L$, since $L^2>L3^E$ eventually.

If that factor is $a^x$, then $H\le a<H3^{E/x}<3^E$, so
$a=qH+r$ by Theorem~41.2. If it is $a^E$, then $E\le a<3E$,
so $a=pE+R$ with $p=1,2$ and $R\in\mathbb N_0[x]$. Here the bound
$3E$ excludes every integer base at least three in the expansion
of $a$ and forces a constant coefficient at $2^x$.
The remaining multiplier
is below $3^E$ and hence has the form $uH+h$ with $u,h\in C_0(H)$.
Distribute it and use $H(E+R)^E=(2E+2R)^E$. The product
$H(2E+R)^E$ would already reach $L4^E$. These give exactly the
upper terms in \eqref{half:top}. The lower contributions form $g$ by
Theorem~44.19, and any $g\in C_0(B)$ is available. Conversely
$g/L$ and every upper contribution divided by $B$ are bounded by
$\exp(Cx^a)$ for some fixed $C,a>0$, since coefficients below $H$
have at most polynomial logarithmic growth. Thus $g=o(B)$ and the
sum is below $L3^E$.

\paragraph{The upper heads below $K$.}
For $f<K$, each occupied $h_R$ and $u_\ell$ must be below $E$, hence is a polynomial
in $\mathbb N_0[x]$. Also $q_\ell=1$, since $q_\ell\ge2$ would give
$q_\ell^x\ge E$. As $V_{R/2}\sim\exp(R/2)$, only $R=ax+k$
with $a=0,1$ and $k\in\mathbb N_0$ can occur. Conversely any such finite
presentation is below $K$, since $e^{1/2}<2$ and $xr_\ell/H\to0$.

Divide the upper part by $B$ and set all $r_\ell$ to zero.
Group the coefficients into $c_{ak}\in\mathbb N_0[x]$, putting the $u_\ell$
into $c_{00}$. With $c=\sqrt e$ this gives
\[
 A=\sum_{a,k} c_{ak}V_{(ax+k)/2},\qquad
 P_a=\sum_k c_{ak}c^k,\qquad
 f/B=e^{x/2}P_1(x)+P_0(x)+o(1).
\]
Indeed the error in replacing $V_{R/2}$ by $e^{R/2}$ is
$O(e^{R/2}R^2/E)$, still $o(1)$ after polynomial multiplication.
The perturbations contribute $o(1)$ as well. Distinct pairs
$(P_1,P_0)$ are ordered lexicographically by eventual growth.
Equality identifies every $c_{ak}$ by transcendence of $c$, so the
\emph{exact} $A$ cancels before further comparisons.

Every pair of polynomials over $\mathbb N_0[c]$ occurs. The ordered set
$\mathbb N_0[c]$ has type $\omega$, including zero. Below any given bound
only finitely many powers and multiplicities occur, effectively
bounded since $c>1$. Polynomial identities and rational enclosures
decide comparison. If $d(v)$ counts the digits strictly below $v$, put
\[
 i(P)=\sum_{m}^{\downarrow}\omega^m d([x^m]P),\qquad
 \alpha(A)=\omega^\omega i(P_1)+i(P_0).
\]
The entire order of upper heads has type
$\omega^\omega\cdot\omega^\omega=\omega^{\omega\cdot2}$.
Head zero gives exactly $C(B)$, while $B$ and $D$ have head
positions $1$ and $2$ since only $0,1$ precede $c$.
Hence $A=1$ gives precisely $[B,D)$. Its sole nonzero coefficient
is $c_{00}=1$. The upper term is therefore $H(H+r)^x$ with
$r\in C_0(H)$, including the fixed term $B$ at $r=0$.
Every $g\in C_0(B)$ can be added independently.

\subsection{The upper term on \texorpdfstring{$[K,F)$}{[K,F)} and the lower head}\label{app:ext-cut}
In this interval $f/B=E+o(1)$ since $x^x/H\to0$.
In \eqref{half:top} a label $R\ge2x$ gives $V_{R/2}\ge V_x\sim e^x$,
which is too large. Multipliers $h_R,u_\ell$ below $E$ are
polynomials. A multiplier reaching $E$ must equal $E$, since on
large integers a strictly larger one would be at least $E+1$.
Also $q_\ell\le2$, as $3^x/E\to\infty$. If all multipliers are below $E$
and every $q_\ell=1$, the previous estimate gives $f/B=o(E)$.
Thus one upper term already contributes at least $E$ after division
by $B$, and every other upper term would add at least one.
If $h_R=E$ then $R=0$, since for $R>0$ the additional factor
$V_{R/2}$ is at least $V_{1/2}\to\sqrt e>1$. If $q_\ell=2$,
then $u_\ell=1$, since $u_\ell\ge2$ would already give $2E$.
The only possibilities for this term are $K$, $EH(H+r)^x$ and
$H(2H+r)^x$. Since $EH(H+r)^x=H(2H+2r)^x$, the entire interval has
the single form
\begin{equation}\label{half:new}
             f=H(2H+r)^x+g,\qquad r\in C_0(H),\quad g\in C_0(B),
\end{equation}
subject to the bound below. The fixed term $K$ occurs when $r=0$.
In particular one upper variable suffices here.

\paragraph{The lower terms in both intervals.}
By \cite[proof of Theorem~44.19, \emph{The domain and a presentation}]{companion}, write
\[
 g=\sum_{R\ne0} b_R(E+R)^E+b_*L+\sum_i v_i(Q_iH+s_i)^x+t,
 \qquad t\in C_0(L).
\]
Here $R\in\mathbb N_0[x]$, $b_R,b_*,s_i\in C_0(H)$, and
$v_i,Q_i,w_i=v_iQ_i^x\in C(H)$. Write
\[
 z_i=s_i/Q_i,\qquad G=\sum_{R\ne0}b_RV_R+b_*+\sum_i w_i,
 \qquad \mathcal M=\left\{\sum_R b_RV_R:b_R\in C_0(H)\right\}
\]
with finite support. Below $K$ put $T=G+x\sum_\ell u_\ell r_\ell$.
For \eqref{half:new} put $A=E$ and
\begin{equation}\label{half:head}
                  T=G+xEr/2 .
\end{equation}
Thus $T\in\mathcal M$ below $K$, and $2T\in\mathcal M$ in \eqref{half:head}.
The first quantity after $BA$ is $LT$. In fact
$f\ge BA+LT$ by convexity, and the difference divided by $L$ is
$o(1)$ by the expansion \eqref{half:mom} below.

\paragraph{The exact cutoff.}
For \eqref{half:new}, $f<F$ is equivalent to $T<x^x$.
Necessity follows from the lower bound. If $T<x^x$, positivity
forces all occupied $R$ to be linear or constant since $V_{x^2}\sim
e^{x^2}$. The $b_R,b_*,w_i,r$ are below $x^x$, hence finite sums
$\sum_{b\ge1}p_b(x)b^x$ with $p_b\in\mathbb N_0[x]$ by the proof of Lemma~41.1. Conversely these restrictions give
$T\le \exp(O(x))=o(x^x)$, proving sufficiency. There is no restriction
on $s_i$ beyond $s_i\in C_0(H)$. At $F$ itself take $r=0$ and
$g=Lx^x$, so $T=x^x$. We test this endpoint separately.

\subsection{Positions of the heads with half-integer coefficients}\label{app:ext-digits}
For $A=E$, apply Proposition~44.15a to $2T$ in \eqref{half:head}.
Replace each $V_R$ by $e^R$ and divide the result by two. This
preserves the order.
Writing $R=ax+k$, the result is a finite sum
\[
                 \sum_{\lambda,m} d_{\lambda m}\,x^m\lambda^x,
 \qquad \lambda=be^a,\quad a,m\in\mathbb N_0,\quad b\in\mathbb N_{>0}.
\]
The rates form a locally finite increasing sequence starting at $1$.
Transcendence of $e$ identifies the pair $(a,b)$ from $\lambda$.
The coefficient sets are exactly
\begin{equation}\label{half:digits}
 \mathcal D_{\lambda m}=
 \begin{cases}
  \mathbb N_0[e]+\tfrac12\mathbb N_0,& a=0,\ b\text{ even},\ m\ge1,\\
  \mathbb N_0[e],&\text{otherwise}.
 \end{cases}
\end{equation}
Indeed $G$ gives all ordinary coefficients independently by choosing
the $b_R$ and $b_*$. In $xEr/2$ a monomial $n x^j p^x$ of $r$
contributes $\tfrac n2 x^{j+1}(2p)^x$. Conversely, take the
fractional part of the constant coefficient in the polynomial in $e$
at each exceptional digit. Whenever it is $1/2$, put
$x^{m-1}(b/2)^x$ into $r$. Their sum realizes all required halves
in a single upper term. All remaining coefficients belong to $\mathbb N_0[e]$.
This argument also gives a canonical representation of each digit,
since the powers of $e$ are linearly independent over $\mathbb Q$.

Compare first by descending rate and then by descending degree.
At a tied rate, transcendence identifies the multiplicity at each
$k$ in $R=ax+k$, including the combined contribution at $k=0$.
Thus the exact summands at that rate cancel before one passes
to a lower rate. At the first unequal rate, the relative error
$O((1+x)^2/E)$ in each replacement remains $o(1)$ after polynomial
multiplication. This gives a direct check of order preservation here.

The position $n(\lambda)$ of
a rate and the position $d_{\lambda m}^*$ of a supplied digit in its
set are computable finite integers, starting with zero. Indeed a
rational upper bound limits the possible $a,b$ and the powers of
$e$ and their multiplicities. Equality reduces to polynomial
identity, and strict inequalities are resolved by rational
enclosures. Each coefficient set has type $\omega$.
Consequently the position and total order type of the heads are
\begin{equation}\label{half:position}
 \beta(T)=\sum_{(\lambda,m)}^{\downarrow}
       \omega^{\,\omega n(\lambda)+m}d_{\lambda m}^*,
 \qquad
 \ot\mathcal T=(\omega^\omega)^\omega=\omega^{\omega^2},
\end{equation}
where $\mathcal T$ is the ordered set of admissible $T$ in \eqref{half:head} with $T<x^x$. To recover any
head from its position, read the finite Cantor expansion, invert the
finite digit counts by enumeration, and use the construction above.

\paragraph{The first half-integer.}
For $J=H(2H+1)^x$, the head $T=xE/2$ has the first positive
digit at $(\lambda,m)=(2,1)$. Since $1$ is the only rate below $2$,
we obtain $\beta(T)=\omega^{\omega+1}$. The factor $1/2$ is now an allowed digit. It could not occur
in $\mathcal M$ at this position, since $G$ alone has digits in $\mathbb N_0[e]$.

\subsection{Separation and the possible presentations at a fixed head}\label{app:ext-sep}
Fix $A>0$ and $T$ in either interval. A \emph{centre} is the
function obtained by taking $t=0$. Each centre admits every
$t\in C_0(L)$. For the variable upper terms use weights $a_\ell$
and arguments $\widetilde z_\ell$ so that the respective normalized factors
are $a_\ell(1+\widetilde z_\ell/H)^x$. Below $K$ take
$(a_\ell,\widetilde z_\ell)=(u_\ell,r_\ell)$. In \eqref{half:new} take the single
pair $(E,r/2)$. In this proof $\widetilde S_j$ denotes the upper moment,
with $\widetilde S_j=\sum_\ell a_\ell\widetilde z_\ell^{\,j}$. The lower moment is
$S_j=\sum_i w_i z_i^j$. In both cases $T=G+x\widetilde S_1$. Expansion gives
\begin{equation}\label{half:mom}
 \frac{f-BA-LT-t}{L}
  =\sum_{j\ge1}\frac{\binom{x}{j}}{(j+1)H^j} A_j,\qquad
  A_j=(j+1)S_j+(x-j)\widetilde S_{j+1}.
\end{equation}
Here the extra factor $H$ in $B/L$ shifts the upper series by
one order. The formula follows by subtracting $1+x\widetilde z_\ell/H$ from the upper
binomial factors and $1$ from the lower ones, using
$(j+1)\binom{x}{j+1}=(x-j)\binom{x}{j}$.

All series in \eqref{half:mom} converge absolutely on a common real
tail for the finitely many terms being compared. Indeed
$x\widetilde z_\ell/H,xz_i/H\to0$, so eventually
$|\widetilde z_\ell/H|,|z_i/H|<1/2$ for all the indices. For fixed $j\ge0$, expand the upper
terms through $j+1$ and the lower terms through $j$. Taylor's
formula gives a remainder $O(H^{-j-1}\exp(Cx^a))$ for some $C,a>0$,
since the weights and arguments are bounded by exponentials of
polynomials. Also $\log(1+t)=O(E\log x)$ by Theorem~41.2, whereas
$\log L=(\log 2)xE$. Hence $t/L=o(H^{-j}\exp(-x^b))$ for every
fixed $j\ge0$ and $b>0$. By Lemma~44.16, the difference between two
distinct combined heads at fixed $A$ is eventually bounded away
from zero in modulus. When $A=E$ apply the lemma to $2T$ and
$2T'$ and divide the bound by two. This difference dominates
the normalized remainder and the tail.
Thus the head orders entire groups.

\paragraph{Finite alternatives.}
Write $d_0$ for the grouped coefficient at $V_0$ of $T$ below
$K$ and of $2T$ at or above $K$. For every $R\ne0$ the grouped
coefficient is $b_R$ in the first case and $2b_R$ in the second.
We read $b_R$ from the given presentation. When $A=E$ and only the
position of $T$ is given, we recover $b_R$ from
\eqref{half:digits}--\eqref{half:position}.
Only the coefficient at $V_0$ can mix the two contributions.
The possible splittings are
\[
\begin{array}{ll}
 A<E: & c_{00}=c_*+\sum_\ell u_\ell,\qquad
 d_0=x\sum_\ell u_\ell r_\ell+b_*+\sum_i v_iQ_i^x,\\[2pt]
 A=E: & d_0=xEr+2b_*+2\sum_i v_iQ_i^x .
\end{array}
\]
Here $c_*\in\mathbb N_0[x]$ is the fixed part. By evaluation at $2$ there
are only finitely many alternatives $p$ up to germ equality.
Below $K$ the first equation bounds all upper weights even for $r_\ell=0$.
In the remaining equations positivity bounds every nonzero parameter
and the number of lower slots. Omit zero summands. A positive slot
with zero perturbation still contributes its weight. Retain it or
absorb it into the corresponding fixed part when one is available. The finite
tests of Theorem~44.19 enumerate all alternatives. Only the $s_i$
and $t$ remain free. For $A=E$ the restrictions on the lower coefficients are automatic
by positivity and $T<x^x$.

Every solution of the displayed equations realizes the given $A,T$.
To see this, restore the fixed upper coefficients other than $c_{00}$
when $A<E$ and the fixed nonzero labels of $G$ in either case. Insert
the listed variable summands and the chosen tail. Thus the finite list
exhausts the possible splittings without requiring unique presentations.

\subsection{The first moment and the remaining ties}\label{app:ext-ties}
For each alternative $p$ write $\widetilde S_{p,j}$ for its upper moments.
For the comparison at this head, let $D_0$
be four times the product of the distinct $Q_{pi}$ over all
alternatives, taking the empty product to be one. The order of $A_1$
is the order of the translated value
\begin{align*}
 y&=D_0\Big(A_1+\sum_{p'} \widetilde S_{p',2}\Big)
      =a_p'+\sum_i M_{pi}s_i,\\
 a_p'&=D_0\Big(x \widetilde S_{p,2}+\sum_{p'\ne p} \widetilde S_{p',2}\Big),\qquad
 M_{pi}=2v_{pi}Q_{pi}^x(D_0/Q_{pi}).
\end{align*}
Use the same finite list, with repetitions, for the translation
in every alternative. The factor four
clears $(r/2)^2$. The quotients denote actual products with one
factor removed. Thus each offset is in $C_0(H)$ and each multiplier
is in $C(H)$. Each alternative therefore
gives a set of the form $a_p'+\sum_i M_{pi}C_0(H)$, with a
singleton when there are no variables. All alternatives undergo
the same increasing affine change of variable, so both ties and
strict order are preserved. Lemma~44.18 of \cite{companion}
computes relative to $Z_+$ the strict position $\mu$ of $y$ in
this finite union. Each attainable value is counted once, including
zero if present. For example, the predecessors of $6$ in
$2C_0(H)\cup3C_0(H)$ are $0,2,3,4$. Its position is $4$.
The ambient position in $C_0(H)$ is $6$, while adding the positions
in the two sets gives $5$ since zero occurs in both.

The distinction between readings and realizations is essential.
At a tied digit the proof of Lemma~44.18 retains each tuple of
source prefixes separately. Combining coordinates from different
tuples could give an inadmissible continuation. Only a complete
value of $y$ counts once in the union.

To count centres above this $y$, return to all original alternatives,
including those with no variable slots. In an equality with $y$,
the grade $y(2)$ bounds every positive $s_i(2)$. Enumerate all
realizing tuples and identify equal centres by the next comparison.

\paragraph{Equality and order of centres.}
For two allocations let $N$ count the distinct nonzero germs among
the $z_i$ and $\widetilde z_\ell$ in both allocations together. An argument
occurring at both levels counts once. At each such $z$ let $w_z$ and
$\delta_z$ be the signed differences of the lower and upper total
weights, respectively. Write $\nabla A_j$ for the difference of the
two readings in the same order. Then
\[
 \nabla A_j=\sum_z\big((w_z+xz\delta_z)+j(w_z-z\delta_z)\big)z^j .
\]
The monic operator
$\prod_z(\mathsf S-z)^2$, where $\mathsf S$ shifts $j$ forward,
annihilates this sequence. The first $2N$ moments suffice to decide
equality of all of them. This bound is sharp for initial moments
by Appendix~\ref{app:ext-sharp}. One may bound $N$ by the total
number of slots on both sides. If $N=0$, all moments vanish.
Equalities as germs extend to the positive axis by analyticity,
so equality of all moments gives equal centres by \eqref{half:mom}.

For $j\ge1$, $D_0^j$ clears $Q_i^j$ and $2^{j+1}$ since $2j\ge j+1$.
Move the negative summands to the other side. Both expressions are
in $C_0(H)$ and comparable using $Z_+$ by Corollary~40.7. At the first unequal $j$
the difference has modulus at least $D_0^{-j}$ on sufficiently
large integers by integrality after clearing. The error bounds for~\eqref{half:mom} make its contribution dominate all later terms and the tails.
Eventual totality therefore gives exactly this order on germs.

\paragraph{Position within the centres.}
Write $\mu=\omega\zeta+b$ with $b<\omega$. Let $m(y')$ count
the distinct centres over $y'$, and $k$ be the zero-based position
of the given centre over $y$. Then
\[
 \sigma=\omega\zeta+\sum_{j<b} m(y_j)+k,\qquad
 \operatorname{pos}(y_j)=\omega\zeta+j .
\]
Every complete row of positive finite multiplicities has type $\omega$.
Find each required $y_j$ by enumeration and the position algorithm.

\subsection{The two individual rank formulas}\label{app:ext-ranks}
At fixed $A,T$ each centre has a full tail of type $\Xi$. Let
$w_A(T)$ denote the order type of the whole group. If an alternative
has $b_*+\sum_i w_i=h>0$, fix its upper parameters and realize the
lower coefficient $h$ by the single term $h(H+s)^x$, $s\in C_0(H)$.
This embeds $C_0(H)$ in the centres. Conversely the $y$-values
belong to $C_0(H)$ and their fibres are finite. The centre type is
then exactly $\Lambda$, since $\omega\Lambda=\Lambda$.

If no such alternative exists, there is only one centre. Below $K$
one can always put the entire $c_{00}$ into the fixed term and take
$G=T$. Hence in this case $d_0=0$ and all perturbations vanish.
At $A=E$ the equation $xEr=d_0$ determines $r$ uniquely, with no
lower variable terms. Thus the rule in both intervals is
\[
 w_A(T)=
 \begin{cases}
 \Xi\Lambda,&\text{some alternative has } b_*+\sum_i w_i>0,\\
 \Xi,&\text{otherwise}.
 \end{cases}
\]

\paragraph{The range $B\le f<K$.}
For each positive head $A<E$ every $T\in\mathcal M$ occurs with the upper
perturbations zero. The least member at $(A,T)$ is $BA+LT$ by convexity
and the fixed realization. For this $T$ choose $d\ge3$ large enough
that its labels have degree $<d$ and its coefficients lie below
$2^{x^d}$. Such a $d$ exists by the exhaustion of $C(H)$ by these
cuts. Proposition~44.15a makes the coefficient of $V_0$ independent
of this choice. Thus the finite-degree rule of Corollary~44.17
applies, and the weights agree with those in $C_0(B)$ by
Theorem~44.19. The
position of this least element within the given $A$ is therefore
$\rho_0(LT)$. Indeed $LT$ is an actual term for $T>0$, given by
replacing $V_R$ by $(E+R)^E$ in the grouped sum.
Each $A$ contributes $\Theta$ since $1+\Theta=\Theta$, and $A=0$
contributes $\rho(B)=\Theta$. It follows that
\begin{equation}\label{half:below-K}
 \boxed{\rho(f)=\Theta\,\alpha(A)+\rho_0(LT)+\Xi\,\sigma+\rho_0(t).}
\end{equation}
For $B$ and $D$ the terms after $\Theta\,\alpha(A)$ vanish.
The positions $1$ and $2$ recover $\rho(B)=\Theta$ and
$\rho(D)=\Theta\cdot2$. Taking all upper heads gives
$\rho(K)=\Theta\,\omega^{\omega\cdot2}$.

\paragraph{The range $K\le f<F$.}
Write $\beta(T)=\omega\xi+n$, $n<\omega$, using \eqref{half:position}.
For $j<n$ let $T_j$ have position $\omega\xi+j$. The final digit
is that at $(1,0)$. Keeping every higher digit fixed and adding
positive integers to this digit produces cofinally many heads with a
positive lower coefficient, since one can add a fixed multiple of $L$.
Each complete row therefore has weight $(\Xi\Lambda)\omega$. We get
\begin{equation}\label{half:above-K}
 \boxed{\rho(f)=\rho(K)+((\Xi\Lambda)\omega)\xi+
              \sum_{j<n}^{\uparrow} w_E(T_j)+\Xi\,\sigma+\rho_0(t).}
\end{equation}
The finite sum is in increasing order of $j$. For each $T_j$ the
digit construction in~\eqref{half:digits} and the finite splittings
above decide its weight. In particular a head with only one centre
contributes just $\Xi$ in this last, possibly incomplete row.

Since $\omega\cdot\omega^{\omega^2}=\omega^{\omega^2}$, summing
the complete rows gives
\[
 \rho(F)=\rho(K)+(\Xi\Lambda)\omega^{\omega^2}.
\]
In particular $[K,F)$ has the same order type as $C_0(Lx^x)$ by
Proposition~41.5, although it contains new centres. For
$J=H(2H+1)^x$ we have $T=xE/2$ and $d_0=xE$. Write
$b_0=b_*+\sum_i w_i$. The equation $xE=xEr+2b_0$ implies $r\le1$.
If $r=0$, then $2b_0=xE$. Since $b_0<x^x$, its unique expansion
from the proof of Lemma~41.1 has nonnegative integer coefficients.
The coefficient of $x2^x$ in $2b_0$ would be even, whereas it is
one in $xE$. The values of $xE$ at positive integers are themselves
even. It is the parity of the coefficient that rules out $r=0$.
Thus $r=1$, $b_0=0$ and $J$ is the only centre at this head.
All preceding rows are complete, so
\[
 K<J<F,\qquad \rho(J)=\rho(K)+(\Xi\Lambda)\omega^{\omega+1}
\]
by $\beta(xE/2)=\omega^{\omega+1}$.

\subsection{Membership, rank computation and inversion}\label{app:ext-algorithm}
\begin{proof}[Completion of the proof of Theorem~\ref{th:exact-oracle}\textup{(ii)}]
Test $f=F$ by germ identity. For either strict range enumerate
the reduced presentations in \eqref{half:top} and \eqref{half:new} with grade bounded by
$f(2)$. In each positive sum or product every constituent has
value at $2$ bounded by that of the whole. The same holds for
the displayed bases and their exponents after trivial powers are
removed. There are finitely many reduced terms of bounded grade by
Section~22, and finitely many polynomials or exponential
polynomials of bounded grade. Use Theorem~44.19 for $C(B)$,
$C(H)$ and $C(L)$ as in its proof. For $f<K$ require in
\eqref{half:top} that $h_R,u_\ell\in\mathbb N_0[x]$, $q_\ell=1$ and
$R=ax+k$ with $a\in\{0,1\}$ and $k\in\mathbb N_0$.
In \eqref{half:new} require the linear or constant labels and the
exponential-polynomial coefficients characterizing $T<x^x$. Test polynomial and exponential-polynomial membership by
bounded enumeration and identity. Compare the
resulting terms with $f$ by the finite identity test. This terminates
also for nonmembers. We use $f(2)$ only for the finite search.
The order is decided by the eventual comparisons above.

\smallskip
\noindent\emph{Computing the rank.}
The membership test supplies a presentation. If the upper sum is
empty, apply Theorem~44.19 to $f<B$. Otherwise determine $A,T$,
keeping the given lower arguments and tail $t$. At fixed $A,T$
enumerate the alternatives of Appendix~\ref{app:ext-sep}.
Compute the first moment position $\mu$ and resolve the remaining
ties as in Appendix~\ref{app:ext-ties}. This gives the position
$\sigma$ of the centre independently of its presentation.

For $B\le f<K$, evaluate \eqref{half:below-K} using the position
$\alpha(A)$ of Appendix~\ref{app:ext-upper} and the earlier rank
$\rho_0(LT)$. For $K\le f<F$, compute $\beta(T)$ by
\eqref{half:position} and recover just the finitely many heads
preceding $T$ in its last row. For each of these heads the finite
list of alternatives decides between the weights $\Xi$ and
$\Xi\Lambda$ in \eqref{half:above-K}. In both cases Theorem~44.19
provides the required lower ranks, including $\rho_0(t)$.
At $F$ use the endpoint formula. This proves the forward reduction
to $Z_+$. For the segment through $D$, restrict the same
procedure to $A=0$, $A=1$ and the endpoint $D$, testing that
endpoint separately. These cases exhaust the segment by
Appendix~\ref{app:ext-upper}.

\smallskip
\noindent\emph{The inverse and the lower bound.}
For a given ordinal through $\rho(F)$, enumerate terms
by number of nodes and then by prefix code, testing membership
before computing ranks. Every such ordinal occurs. The first
match is its canonical representative. Conversely, given the
inverse, enumerate the hereditary Cantor forms through $\rho(F)$
by finite code and compare the returned terms with the input
by germ identity. The matching ordinal is its rank.
Section~\ref{sec:rankannouncement} gives the converse reduction
on each closed segment and, with the shifted queries, on
$L_3<f<L_4$.
\end{proof}

\begin{example}[An incomplete row]\label{ex:row}
Consider $J+(E+1)^E$. Its head is $xE/2+V_1$. The last digit is
$e$, preceded by $0,1,2$ in $\mathbb N_0[e]$. The compulsory half
at $(2,1)$ forces $r=1$ throughout this part of the row. The three
preceding weights are therefore $\Xi,\Xi\Lambda,\Xi\Lambda$.
The given term is the least centre at its head and has zero tail.
Thus \eqref{half:above-K} gives
\[
 \rho\bigl(J+(E+1)^E\bigr)
  =\rho(J)+\Xi+\Xi\Lambda+\Xi\Lambda
  =\rho(J)+(\Xi\Lambda)\cdot2 .
\]
\end{example}
\paragraph{Dependence on the equality test.}
The calculation of $\rho(F)$ uses only the order types of the heads
and the two possible weights. For a general individual rank we also
locate a first moment in a finite union. Lemma~44.18 computes
that position relative to $Z_+$. The reductions in both directions
and the membership test are independent of \eqref{sch:real-input}.
With this input, Theorem~\ref{th:specialize} decides $Z_+$ and
therefore gives ordinary algorithms for both maps.

\subsection{Examples of equal readings}\label{app:ext-examples}

\paragraph{Three centres at the same first moment.}
We first apply~\eqref{half:below-K} to a tie between distinct centres.
Fix $A=2$ and $T=2x+1$. The upper weights sum to at most two.
Since $x\widetilde S_1\le T$, every nonzero upper perturbation is constant.
Put $c=\widetilde S_1\in\{0,1,2\}$. Uniqueness forces the entire lower head
to be the coefficient $(2-c)x+1$ at $V_0$. Thus every $Q_i=1$.
By distributivity we may split the lower weights into $2-c$ copies
of $x$ and one copy of $1$, allowing zero arguments. For $A_1<2x$
the only possible readings, in successive groups, are
\[
 2n\quad(c=0),\qquad x-1+2n\quad(c=1),\qquad
 2x-2\quad(c=2),\qquad n\in\mathbb N_0 .
\]
An active weight-$x$ slot already contributes $2x$, and a nonconstant
argument in the unit slot is at least $x$. At $c=2$ the two upper
unit arguments are $(1,1)$ or $(0,2)$ up to permutation, and the
latter gives $4(x-1)$. Each listed reading has a single centre.

At $A_1=2x$ there are exactly three centres, in increasing order.
\[
 \begin{array}{clc}
 \toprule
   &\text{Centre}& A_2\\
 \midrule
 C_1&2H(H+1)^x+(H+1)^x&2x-1\\
 C_2&2B+x(H+1)^x+(x+1)L&3x\\
 C_3&2B+2xL+(H+x)^x&3x^2\\
 \bottomrule
 \end{array}
\]
For $c=1$ the unit argument would be $(x+1)/2$, impossible at
even integers. For $c=0$ we need argument $1$ in a single weight-$x$
slot or argument $x$ in the unit slot. For $c=2$ we need $(1,1)$
and unit argument $1$. The preceding readings have type
$\omega+\omega+1$, so $\sigma(C_j)=\omega\cdot2+j$.
We have $\alpha(2)=3$ since $0,1,\sqrt e$ precede $2$. The earlier lower heads have slopes $0,1$
with arbitrary constant digit in $\mathbb N_0[e]$, followed by $2x$ of
weight $\Xi\Lambda$. Hence, for $1\le j\le3$,
\[
 \rho(C_j)=\Theta\cdot3+(\Xi\Lambda)(\omega\cdot2+1)+\Xi(\omega\cdot2+j).
\]

\paragraph{Five centres at one reading.}
Keep $T=2x+1$ and take $A=1$. The upper argument is $r=0,1,2$.
At $A_1=4x$, $r=1$ is impossible by parity. For $r=0$ the two
weight-$x$ arguments and the coefficient of $x$ in the unit argument
sum to two, giving four choices up to permutation. For $r=2$ only
the unit argument $2$ remains. The five $A_2$ values in order are
$6x,8x-4,12x,3x^2+3x,12x^2$ (see also \cite[\emph{Five centres over one reading}]{companion}).

\paragraph{Two presentations of one centre.}
For an application of~\eqref{half:above-K}, take $A=E$ and $T=3xE/2$.
The equation $2b_0=(3-r)xE$ admits
just $r=1,3$ by the same coefficient parity test as at $J$.
When $r=1$, the single monomial $xE$ is either fixed or has a
single variable slot with $Q=1$ or $2$. Thus the centres are
\[
 P_s=H(2H+1)^x+x(2H+s)^x\quad(s\in C_0(H)),\qquad R=H(2H+3)^x .
\]
For instance, $x(2H+2)^x=xE(H+1)^x$ gives two presentations
at $s=2$. Since $A_1(R)-A_1(P_s)=E((2-s)x-2)$, the first four
centres are $P_0,P_1,R,P_2$. Each admits every tail below $L$.
Although $R(2)=19\,600<19\,602=P_1(2)$, we have $P_1<R$ eventually.

At this head the digit at $(2,1)$ is $3/2$. Exactly $0,1/2,1$
precede it in~\eqref{half:digits}, and all other digits vanish.
Thus $\beta(T)=\omega^{\omega+1}\cdot3$. Put
$\theta_*=\rho(K)+(\Xi\Lambda)\omega^{\omega+1}\cdot3$. All preceding
rows are complete, so~\eqref{half:above-K} gives
\[
  \rho(P_0)=\theta_*,\quad \rho(P_1)=\theta_*+\Xi,\quad
  \rho(R)=\theta_*+\Xi\cdot2,\quad \rho(P_2)=\theta_*+\Xi\cdot3 .
\]
The next centre is $P_3$, of rank $\theta_*+\Xi\cdot4$. Counting both
presentations at $s=2$ would give $\theta_*+\Xi\cdot5$ instead.

\subsection{Sharpness of the mixed moment bound}\label{app:ext-sharp}
For every $N\ge1$ there are two centres $f,g\in[B,K)$ with the same
heads $A,T$ whose presentations together involve exactly $N$
distinct nonzero arguments and whose mixed moments in
\eqref{half:mom} satisfy
\[
 A_j(f)=A_j(g)\quad(1\le j<2N),\qquad A_{2N}(f)\ne A_{2N}(g).
\]
Thus the initial segment of moments in Appendix~\ref{app:ext-ties}
cannot be shortened in general. An explicit solution by Hermite
interpolation is given in \cite[Proposition~44.23a]{companion}.
We give a direct matrix argument here.

\begin{proof}
Choose distinct positive integers $z_1,\ldots,z_N$. Consider the
square matrix with rows indexed by $1\le j\le 2N$ and the two
columns $z_i^j,jz_i^j$ for each $i$. A vector $(e_j)$ in its left
kernel gives a polynomial $P(Z)=\sum_{j=1}^{2N}e_j Z^j$ satisfying
$P(z_i)=z_iP'(z_i)=0$ for every $i$. Since $P(0)=0$ as well,
the degree bound forces $P=0$.

Solve the system over $\mathbb Q$ with right side the last unit
vector. Multiply the solution by a common denominator and then by
$\prod_i z_i$. The resulting pairs $(c_i,d_i)$ are integral,
as are $\delta_i=(c_i-d_i)/z_i$, and for some positive integer $q$
\[
 \sum_{i=1}^N(c_i+j d_i)z_i^j=
 \begin{cases}
  0 & 1\le j<2N,\\
  q & j=2N .
 \end{cases}
\]
No pair $(c_i,d_i)$ vanishes. Otherwise the first $2N-2$ rows
would force the remaining pairs to vanish by the same argument.
For $N=1$ this follows directly from $q>0$.

To realize the solution, form the signed expression
\[
 \sum_{i=1}^N (c_i+xd_i+H\delta_i)(H+z_i)^x
  -\Bigl(\sum_{i=1}^N\delta_i\Bigr)B
  -(x+1)\Bigl(\sum_{i=1}^N c_i\Bigr)L .
\]
Write this expression as $f-g$ by splitting the coefficients
of $1,x,H$ separately into positive and negative parts and omitting
zero summands. If either side lacks an upper term, add $B$ to both.
This gives two positive Skolem expressions with zero tail.
The multiple of $B$ cancels the difference of the upper heads.
The multiple of $L$ cancels the difference of the lower heads since
$c_i+xd_i+xz_i\delta_i=(x+1)c_i$. These corrections introduce no
nonzero argument. Each expression is at least $B$ and its quotient
by $B$ tends to a finite constant, so both lie below $K$.
Their mixed moments differ by
\[
 \nabla A_j
  =\sum_i\bigl((j+1)(c_i+xd_i)+(x-j)z_i\delta_i\bigr)z_i^j
  =(x+1)\sum_i(c_i+j d_i)z_i^j .
\]
The first nonzero difference is therefore $\nabla A_{2N}=q(x+1)$.
\end{proof}

\paragraph{An example with two arguments.}
For $z_1=1,z_2=2$ take $(c_1,d_1,\delta_1)=(4,4,0)$ and
$(c_2,d_2,\delta_2)=(-5,1,-3)$.
The two centres are
\[
 \begin{aligned}
  f&=3B+(4+4x)(H+1)^x+x(H+2)^x+(x+1)L,\\
  g&=3H(H+2)^x+5(H+2)^x .
 \end{aligned}
\]
Both have $A=3$ and $T=6x+5$. Here
$\nabla A_j=(x+1)(4+4j+(j-5)2^j)$, so the first three moments
agree and $\nabla A_4=4(x+1)$. Hence $g<f$ by \eqref{half:mom}.

\section*{Acknowledgements}
The author acknowledges support by FWO project G0ABD26N.

\paragraph{Use of AI tools.}
I used ChatGPT (OpenAI) extensively to carry out and cross-check
the ordinal rank calculations in Sections~\ref{sec:projection}--\ref{sec:rankannouncement}
and Appendices~\ref{app:exact-ranks} and~\ref{app:extension}.
It helped me develop the direct proof of Theorem~\ref{th:fixed-fibre},
derive the threshold in Theorem~\ref{th:mult} and work out the
examples in Appendix~\ref{app:extension}. I also used ChatGPT to
revise the text and to write the four Python scripts supplied with
the paper. These scripts reproduce the finite counts in
Section~\ref{sec:projection} and Appendix~\ref{app:counts} and check
selected estimates, centre comparisons and mixed moment calculations.

I used Astra (OpenAI) for exploratory discussions of rank computations
and drew on a suggestion by Claude (Anthropic) in drafting this
disclosure. I thank Claude Fable (Anthropic) and ChatGPT for their
assistance with my September 2026 preprint on finite towers~\cite{AWbounds}.

In my view, a human collaborator who contributed as much as ChatGPT
did to this work would ordinarily merit coauthorship.
I take full responsibility for the contents of this paper.

\end{document}